\documentclass[10pt,dvipsnames,reqno]{amsart}
\usepackage{ifpdf}
\ifpdf 
\usepackage{graphicx}
\usepackage{xcolor}
\else 
\usepackage[dvipdfmx]{graphicx}
\usepackage[dvipdfmx]{xcolor}
\fi
\usepackage{amssymb,amsmath,amsthm}
\usepackage[all]{xy}
\newcommand{\bbZ}{{\mathbb{Z}}}
\newcommand{\bbC}{{\mathbb{C}}}
\newcommand{\bbP}{{\mathbb{P}}}
\newcommand{\bbF}{{\mathbb{F}}}

\newcommand{\frakS}{\mathfrak{S}}
\newcommand{\frakA}{\mathfrak{A}}

\newcommand{\calL}{\mathcal{L}}
\newcommand{\calB}{{\mathcal{B}}}
\newcommand{\calH}{{\mathcal{H}}}

\newcommand{\calW}{{\mathcal{W}}}
\newcommand{\calS}{{\mathcal{S}}}
\newcommand{\calA}{{\mathcal{A}}}

\newcommand{\da}{\dasharrow}
\newcommand{\Co}{{\mathrm{BC}}}
\newcommand{\Ma}{{\mathrm{Ma}}}
\newcommand{\Bu}{{\mathrm{Bu}}}
\newcommand{\PSp}{\mathrm{PSp}}

\newcommand{\PSU}{\mathrm{PSU}}

\newcommand{\He}{\mathrm{He}}
\newcommand{\I}{\mathrm{I}}
\newcommand{\Pic}{\mathrm{Pic}}
\newcommand{\beq}{\begin{equation}}
\newcommand{\eeq}{\end{equation}}

\usepackage[
        colorlinks=true,
        urlcolor=blue,       
        filecolor=blue,     
        linkcolor=blue,       
        citecolor=blue,         
        pdftitle= {A note on regular line graphs on a smooth quartic surface},
        pdfauthor={Igor V. Dolgachev, Piotr Pokora},
        pagebackref,
        pdfpagemode=UseNone,
        bookmarksopen=true]
        {hyperref}

\date{}
\newtheorem{theorem}{Theorem}[section]
 \newtheorem{proposition}[theorem]{Proposition}
 \newtheorem{lemma}[theorem]{Lemma}
 \newtheorem{corollary}[theorem]{Corollary}

 \theoremstyle{definition}
 \newtheorem{example}[theorem]{Example}
 
 \newtheorem{remark}[theorem]{Remark}

\title{A note on regular line graphs on a smooth quartic surface}
\author{Igor V. Dolgachev}
\address{Igor V. Dolgachev : Department of Mathematics, University of Michigan, 530 Church Street, Ann Arbor, MI 48109, USA}
\author{Piotr Pokora}
\address{Piotr Pokora : Department of Mathematics, University of the National Education Commission Krakow, Podchor{\fontencoding{T1}\selectfont\k{a}}\.{z}ych 2, PL-30-084 Krak\'ow, Poland}
\dedicatory{To the memory of Tetsuji Shioda}
\begin{document}
\begin{abstract}
Using the geometry of the Maschke and Burkhardt finite linear groups, we realize 
several regular graphs as the incidence graphs of lines on a smooth quartic surface. Among them are 
 $k$-regular graphs of order $n$ with $(n,k) = (20,6), (20,7), (24,8)$, $(30,8)$ and two non-isomorphic strongly regular graphs
  with $(n,k) = (40,12)$. 
 All these graphs have a large group of symmetries.

\end{abstract}
\maketitle

\section{Introduction} 
\noindent
This note addresses the following question:
\begin{itemize}
\item Let $\Gamma$ be a connected $k$-regular (always assumed to be undirected) graph with $n$ vertices 
(we say it is of order $n$). Does there exist a nonsingular quartic 
surface $X$ that realizes the adjacency relation between its vertices 
by the incidence relation on a set of $n$ lines on $X$? If it does, find a geometric 
construction of the corresponding quartic surface.

\end{itemize}
Note that, in many cases, the existence can be proved by lattice-theoretic methods.  We are more interested in 
a geometric construction that works for any algebraically closed ground field excluding some small characteristics (the present paper assumes only that $p \ne 2,3$).
 
A 3-regular line graph of order $2d$ can be considered  
as a stable canonical curve of 
genus $g = d+1$. It is an ample divisor that defines a K3 surface of degree $2d$, where it occurs as 
 a hyperplane section. All such hyperplane sections were described in \cite{DegtyarevGokova}.  Applying the Global Torelli Theorem, one can deduce from this a classification 
of $3$-regular line graphs on smooth quartic surfaces. For example, one can give a purely geometric construction 
of the Petersen graph as a hyperplane section of a K3 surface of degree 10, but a geometric construction 
of its realization on a quartic surface presents a challenging problem for us.

Of course, the problem is a special case of a more general problem of a realization of a regular graph by, for instance, 
smooth rational curves of some degree $d$ on any nonsingular surface in $\bbP^n$.  However, we restrict ourselves to this modest question. 

A graph realized by lines on a nonsingular quartic surface will be called a \emph{line graph}.

First, observe that the spectrum of the adjacency matrix $A$ of a $k$-regular graph $\Gamma$ of order $n$ is equal to 
$k=\theta_1\ge \ldots\ge \theta_s$ with $\sum_{i=1}^s\theta_i^2 = kn$ for some $s\le n$, see \cite[Proposition 3.3.1]{Brouwer}. 
In particular, a quadratic space over $\mathbb{Q}$ defined by the matrix 
 $A-2\I_n$ must contain an orthogonal direct summand  
 of Sylvester signature $(t,-1,\ldots,-1)$ with $|t|\le 1$, and hence 
$\theta_2 \le  2$. In fact, we will additionally assume that some positive linear combination 
of lines contains an ample divisor, so $t= 1$. Since, by Beniamino Segre's theorem (see \cite{RamsSchutt} for a complete proof), the number of lines on a smooth quartic surface 
is less than or equal to $64$, we also have $n\le 64$. 
We call a regular graph satisfying the previous three conditions an \emph{admissible regular graph}.

The following are some examples of regular line graphs we know. 
\begin{itemize}
\item[(a)] Complete graphs $K(3)$ and $K(4)$ -- easy to realize.
\item[(b)] The regular graph with $(n,k) = (16,6)$ -- realized on the Fermat surface.
\item[(c)] The bipartite regular graph with $(n,k) = (32,10)$ -- the Traynard surface 
\cite[Vol. 2, Example 12.4.10]{CAG}.
\item[(d)] The Schur graph with $(n,k) = (64,18)$ and its subgraph with $(n,k) = (24,8)$ -- see \cite{NaskreckiPokora}.
\end{itemize}

Suppose we have a $k$-regular line graph of order $n$ on a smooth quartic surface $X$. 
Let $x$ be the intersection point of two lines, and let $m_x\ge 2$ be the number of lines containing $x$. 
In the corresponding line 
graph $\Gamma$, the point $x$ defines $\binom{m_x}{2}$ edges forming a complete 
subgraph $K(m_x)$ in $\Gamma$. We say that the line configuration realizing a $k$-regular admissible graph is 
\emph{$m$-uniform} if  $m_x=m$ is the same for all intersection points. Taking the tangent plane at the intersection point, we see that 
$m\le 4$. If $\Gamma$ is $m$-uniform,
$k = (m-1)t$, where $t$ is the number of intersection points on each line.  The number 
of edges $e$ satisfies the identity $kn = 2e$. 
We look for a nonsingular quartic surface realizing the graph. For example, 
assume $m = 2$. A quartic surface depends on $34$ parameters. If it contains 
the intersection points and has $5-k$ additional points on each line,
then it must contain all the lines. 
So, if 
\beq\label{bound}
\frac{kn}{2}+n(5-k) = n\bigg(5-\frac{k}{2} \bigg)\le 34,
\eeq
 we expect to find a nonsingular quartic surface realizing the graph.
Solving the inequality, we obtain, among others, the following possible graphs:
\vskip6pt
\begin{enumerate}
\item  An $n$-gon with $(n,k) = (n,2),\  n\le 8$.
\item  The complete graph $K(4)$ and the octahedron graph with $(n,k) = (6,4)$. 
\item A cubic graph with $(n,k) = (6,3)$ and $e = 9$:
\begin{figure}[htbp]
\centering
\setlength{\unitlength}{0.7pt}
\begin{picture}(280,96)(-55,-5)
\qbezier(-50,0)(-25,43)(0,86)
\qbezier(-25,16)(-12.5,37)(0,58)
\qbezier(0,86)(25,43)(50,0)
\qbezier(0,58)(12.5,37)(25,16)
\qbezier(50,0)(0,0)(-50,0)
\qbezier(25,16)(0,16)(-25,16)
\qbezier(-50,0)(-37.5,8)(-25,16)
\qbezier(0,86)(0,72)(0,58)
\qbezier(50,0)(37.5,8)(25,16)
\qbezier(120,86)(120,43)(120,0)
\qbezier(120,86)(145,43)(170,0)
\qbezier(120,86)(170,43)(220,0)
\qbezier(170,86)(145,43)(120,0)
\qbezier(170,86)(170,43)(170,0)
\qbezier(170,86)(195,43)(220,0)
\qbezier(220,86)(170,43)(120,0)
\qbezier(220,86)(195,43)(170,0)
\qbezier(220,86)(220,43)(220,0)
\put(-50,0){\circle*{6}}
\put(0,86){\circle*{6}}
\put(50,0){\circle*{6}}
\put(-25,16){\circle*{6}}
\put(0,58){\circle*{6}}
\put(25,16){\circle*{6}}
\put(120,86){\circle*{6}}
\put(170,86){\circle*{6}}
\put(220,86){\circle*{6}}
\put(120,0){\circle*{6}}
\put(170,0){\circle*{6}}
\put(220,0){\circle*{6}}
\end{picture}
\caption{Cubic graphs}
\end{figure}
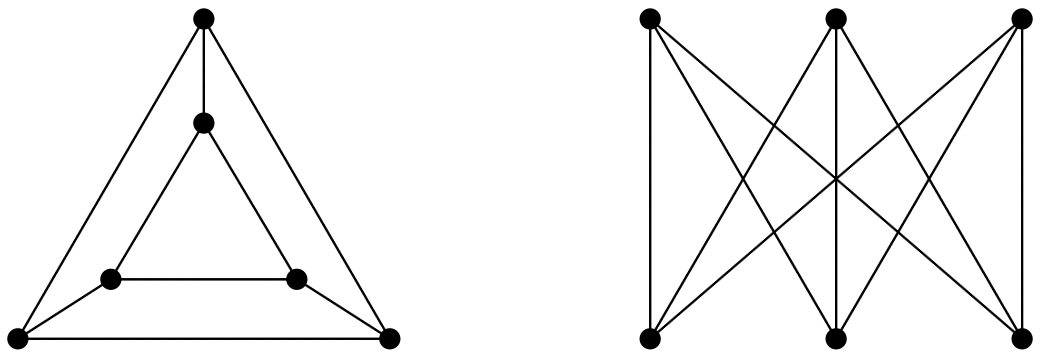
\vskip6pt
\item  A bipartite $4$-regular line graph of order $10$ was constructed in \cite{Todd3}.
The linear system of quartic surfaces containing the line configuration defines a birational isomorphism 
from $\bbP^3$ to a normal quartic hypersurface in $\bbP^4$ with $40$ nodes. 
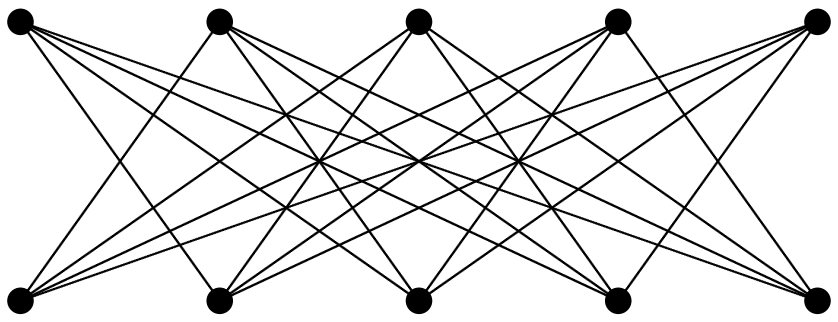
\begin{figure}[htbp]
\centering
\setlength{\unitlength}{0.75pt}
\begin{picture}(210,80)(-5,-5)
\qbezier(0,70)(25,35)(50,0)
\qbezier(0,70)(50,35)(100,0)
\qbezier(0,70)(75,35)(150,0)
\qbezier(0,70)(100,35)(200,0)
\qbezier(50,70)(25,35)(0,0)
\qbezier(50,70)(75,35)(100,0)
\qbezier(50,70)(100,35)(150,0)
\qbezier(50,70)(125,35)(200,0)
\qbezier(100,70)(50,35)(0,0)
\qbezier(100,70)(75,35)(50,0)
\qbezier(100,70)(125,35)(150,0)
\qbezier(100,70)(150,35)(200,0)
\qbezier(150,70)(75,35)(0,0)
\qbezier(150,70)(100,35)(50,0)
\qbezier(150,70)(125,35)(100,0)
\qbezier(150,70)(175,35)(200,0)
\qbezier(200,70)(100,35)(0,0)
\qbezier(200,70)(125,35)(50,0)
\qbezier(200,70)(150,35)(100,0)
\qbezier(200,70)(175,35)(150,0)
\put(0,70){\circle*{6}}
\put(50,70){\circle*{6}}
\put(100,70){\circle*{6}}
\put(150,70){\circle*{6}}
\put(200,70){\circle*{6}}
\put(0,0){\circle*{6}}
\put(50,0){\circle*{6}}
\put(100,0){\circle*{6}}
\put(150,0){\circle*{6}}
\put(200,0){\circle*{6}}
\end{picture}
\caption{The bipartite graph with $(n,k) = (10,4)$}
\end{figure}
\end{enumerate}

\vskip5pt
A $k$-regular graph of order $n$ is called \emph{strongly regular} with \emph{parameters} $(n,k,\lambda,\mu)$ if, for any 
two adjacent vertices, there are $\lambda$ vertices 
adjacent to both of them, and, for any two non-adjacent vertices, there are $\mu$ vertices adjacent to both of them.
One can find the list of strongly regular graphs of order $\le 100$ in \cite[9.9]{Brouwer}. 
An example of a strongly regular graph is the \emph{Schl\"afli graph}  
with parameters $(27,16,10,8)$  or 
its complement with parameters $(27,10,1,5)$. The latter one is isomorphic to the line graph of 27 lines on a nonsingular cubic surface. 

The Fermat 6-regular graph of order $16$, which we introduced earlier, is an example of 
a strongly regular graph with parameters $(\lambda,\mu) = (2,2)$ (see Remark \ref{fermat}). 
Another example of a strongly regular 
graph is the \emph{Petersen graph} with $(n,k,\lambda,\mu) = (10,3,0, 1)$. 
It is an admissible regular graph (since it is realized on a del Pezzo surface of degree 5 or on a nonsingular K3 surface of degree $10$).

It is known that any eigenvalue of the adjacency matrix of a strongly regular graph, different from $k$, satisfies the quadratic equation 
$$x^2-(\lambda-\mu)x-(k-\mu) = 0$$\cite[Theorem 9.12]{Brouwer}.  Since $\mu\le k$ and $\lambda\le k-1$, it follows that the two eigenvalues are distinct. 
Therefore, the spectrum consists of three distinct eigenvalues $k>r\ge 0>s$, where $rs = \mu-k$. Hence, if $k\ge 3$, the graph is admissible if and only if $n\le 64$ and $r\le 2$. This is not always the case. For example, the Schl\"afli graph, whose vertices are the $27$ lines on a nonsingular cubic surface, two vertices being adjacent if the lines are skew, is strongly regular with parameters $(27,16,10,8)$. Its eigenvalues are $16$, $4$ and $-2$, with multiplicities $1$, $6$ and $20$. Thus, $r = 4 > 2$, and the matrix $A-2\I_{27}$ has $7$ positive eigenvalues, so the Schl\"afli graph is not admissible. On the other hand, its complement, the intersection graph of the $27$ lines, has parameters $(27,10,1,5)$ and eigenvalues $10$, $1$ and $-5$, with multiplicities $1$, $20$ and $6$; hence, it is admissible.

\vskip5pt
Recall that the \emph{girth} of a graph $\Gamma$ is the minimal cardinality of a cycle subgraph. 
The girth of a line graph $\Gamma$ on a quartic surface is the minimal $g$ such that the surface contains an 
elliptic fibration 
with a fiber of type $\tilde{A}_{g-1}$ or, if $g=3$, $\tilde{A}_2^*$ ($\I_g$ or IV in Kodaira's notation).
A $k$-regular graph of girth $5$ contains at least $k^2+1$ vertices (the Moore bound). 

For example, 
the Petersen graph has $k = 3$ and $g = 5$, and it has $10$ vertices. Also, a triangle-free strongly regular graph 
must be of type $(n,k,0,l)$. There are only a few such primitive graphs of order $\le 64$: the pentagon, the Petersen graph, the Clebsch graph with parameters $(16,5,0,2)$,\footnote{In graph theory, the name is explained by Clebsch's discovery of this graph as a line graph on a quartic surface. The reason is a real mystery. First, the quartic surface is a del Pezzo quartic surface with its 16 lines, and, second, quartic del Pezzo surfaces are known in the classical literature as Segre quartic surfaces, in honor of Corrado Segre, who classified quartic del Pezzo surfaces, their singular degenerations, and their projections.}
and the graphs with parameters 
$(50,7,0,1), (56,10,0,2)$ \cite[9.9]{Brouwer}.

The novel idea, inspired by a paper by the second author and Tomasz Szemberg \cite{PokoraSzemberg}, is to realize a regular graph by the incidence 
relation between 
$(N-1)$-planes and $(N-2)$-lines 
on an irreducible  quartic hypersurface $V_4^N\subset \bbP^{N+1}, N\ge 3$. A line graph on a quartic surface is called 
\emph{$N$-liftable} if it is realized 
on a general linear section of an irreducible quartic hypersurface $V_4^N$. Note that the quartic hypersurface $V_4^N$ must be highly singular. 
Each $(N-1)$-subspace $L$ contains a complete intersection of two cubic hypersurfaces in $L$ inside the singular 
locus of the hypersurface.
However, a general two-dimensional linear section is smooth.

In this note, we give two examples of this construction. It allows us to 
realize a $7$-regular graph of order $20$ and a  
$12$-regular graph of order 40. The former graph is 4-liftable, and the latter graph is 3-liftable. It is contained 
in a general hyperplane section of the Burkhardt quartic hypersurface.
As a by-product of our exposition of the Maschke and Burkhardt finite linear groups, we construct 
the Fermat line graph from above realized on a quartic surface not isomorphic to the Fermat quartic surface. 

In 
Section \ref{sectdesmic}, we study a six-fold cover of a special desmic quartic surface and show that it contains 
line graphs with $(n,k) = (24,8)$ and $(40,12)$, the second one being strongly regular. The first graph turns out to be isomorphic 
to the line graph on the Schur quartic studied in \cite{Hohn, NaskreckiPokora, Nukui, Nurowski}. In fact, the surface is projectively isomorphic to the Schur quartic (see Section \ref{schur}). Quite unexpectedly, 
the second graph has the same parameters as the line graph contained in a general hyperplane section of the 
Burkhardt quartic hypersurface. However, the two graphs are not isomorphic (see Section \ref{sectburkhardt}).

In Section \ref{secthessian}, we study a six-fold cover of the Hessian surface of the Clebsch diagonal cubic surface 
and show that it realizes a 6-regular graph of order 20 and an $8$-regular graph of order $30$.

\section*{Acknowledgements}
We are grateful to Alex Degtyarev for answering numerous questions on line configurations on quartic surfaces, and to Matthias Sch\"utt for his helpful comments on the paper.

\section{Pascal construction} A $d$-simplex in $\bbP^n$ is the union $\Delta$ of $d+1$ linearly independent hyperplanes.
Each hyperplane is called a \emph{facet} of the $d$-simplex. Suppose we have two $d$-simplices $\Delta_1$ and $\Delta_2$ in 
general linear position. They intersect along the union 
of $(d+1)^2$ codimension-$2$ subspaces $L_1,\ldots, L_{(d+1)^2}$, lying by $d+1$ in each 
facet of any of the two $d$-simplices. Suppose
we can choose one $L_i$ from each facet of $\Delta_1$ such that they span a hyperplane in $\bbP^n$ different from a facet of $\Delta_2$. Then, there is a 
residual hypersurface of degree 
$d$ that contains the remaining $(d+1)^2-(d+1) = d(d+1)$ linear subspaces of dimension $n-2$.

Let us count the number of parameters for the residual hypersurface of degree $d$. 
A choice of a pair of $d$-simplices is the same as a choice of two sets of $d+1$ points in the dual projective space. 
 The choice of $\Delta_1$ and $\Delta_2$ depends on 
$(2(d+1)-n-2)n = (2d-n)n$ parameters, up to a projective equivalence. The condition that $d+1$ of $(n-2)$-planes are contained in a hyperplane 
is that, in the dual projective space, $d+1$ lines have a common point. Since a line is defined by $n-1$ equations, 
the rank of the matrix of size $(d+1)(n-1)\times (n+1)$ must be less than or equal to $n$. 
So, we expect that the construction depends on 
\begin{eqnarray}\label{moduli}
M = (2d-n)n-d(n-1)+1 = d(n+1)-n^2+1
\end{eqnarray}
parameters, up to projective equivalence.

\begin{example} Take $(n,d) = (2,2)$. We have two triangles intersecting at nine points; three of them, 
taken by one from each side of one of the 
triangles, are collinear.
The remaining $6$ points must lie on a conic. This is the converse of Pascal's Theorem. 

 Take $(n,d) = (3,2)$. Then the residual hypersurface is a quadric containing 6 lines lying in twos in three planes.
 The lines form a pair of triples of skew lines lying in the quadric.
This is also the converse of the spatial Pascal Theorem: a pair of triples of skew lines lying in different rulings of a 
smooth quadric surface defines three planes spanned by a pair of intersecting lines;
 these planes intersect in three coplanar lines.
\end{example} 
 
\begin{example} If $(n,d) = (4,3)$, the second author and Szemberg proved that the residual cubic hypersurface is the 
Segre cubic primal 
with 10 nodes and 15 planes \cite{PokoraSzemberg}. Note that \eqref{moduli} implies that the number of 
parameters for the residual cubic hypersurface is equal to zero. This agrees with the fact that a 10-nodal cubic 
hypersurface is unique, up to a projective isomorphism.
The dual hypersurface of the Segre cubic primal is the Castelnuovo-Richmond quartic (also known as the Igusa 
quartic) (see \cite[Vol. 2, \S 9.5]{CAG}).

It is singular along 15 lines, which, together with their intersection points,
realize the famous \emph{Cremona-Richmond configuration} $(15_3)$. Under the duality map, the configuration of the 12 planes on the Segre cubic primal 
corresponds to the complement in the Cremona-Richmond configuration to the set of 3 lines intersecting at one point
and the remaining $6 = 2+2+2$ points on these lines.  The configuration of $12$ planes and $8$ lines is the 
configuration $(12_2,8_3)$. This configuration is isomorphic 
 to the configuration $(12_2,8_3)$ of 12 edges and 8 vertices of a cube. 
 
 A general hyperplane section of the Segre cubic primal is a cubic surface with a configuration of 12 lines and 8 tritangent planes of 
 type $(12_2,8_3)$. If we choose a model of the surface as the blow-up of 6 points $p_1,\ldots,p_6$ in the plane, then 
 the 12 lines are the proper transforms of 15 lines $\overline{p_ip_j}$ except the triangle of lines 
 $\overline{p_1p_2},\overline{p_3p_4},\overline{p_5p_6}$. The 15 lines are sides of $15$ triangles indexed by synthemes 
 $(ij,kl,mn)$. Each triangle contains three lines, and each line belongs to three triangles. This is how Luigi Cremona discovered what is now called 
 the Cremona-Richmond configuration. Our configuration is obtained by throwing away one triangle of lines. This leaves us with 
 12 lines and $8 = 15-7$ triangles. Each line belongs to two triangles, giving us the configuration $(12_2,8_3)$ of 
 lines and triangles. 
 \end{example} 

\begin{example} The subsequent paper of Szemberg \cite{SzembergSzpond}, this time, jointly with Justyna Szpond, studies the case $(n,d) = (4,4)$. The construction of the residual quartic hypersurface depends on $5$ parameters. The authors show that one can choose special 
parameters such that the residual hypersurface is projectively isomorphic to the \emph{Burkhardt quartic hypersurface} 
that can be uniquely characterized by the property that it has 45 ordinary 
nodes. There is a rich, beautiful geometry of this famous hypersurface which can be found in many easily available 
sources (see, for example, \cite{Baker},  \cite{Hunt} and \cite{Todd}). 

Applying \eqref{moduli}, we obtain that the Pascal construction
for $(n,d) = (5,4)$ defines a unique quartic hypersurface in $\bbP^5$. Its hyperplane sections define a $5$-dimensional family of residual quartic hypersurfaces $Q$ in $\bbP^4$ obtained by the Pascal 
construction for $(n,d) = (4,4)$. Their general hyperplane sections 
 are smooth quartic surfaces $Q_H$ in $\bbP^3$. 

A general residual quartic hypersurface contains $5^2-5 = 20$ planes. 
Each plane intersects $7$ other planes along a line. A general hyperplane section gives us a smooth quartic surface containing
a $7$-regular line graph of order $20$.  Let $H_1,\ldots,H_5$ and $H_1',\ldots,H_5'$ be the two sets of hyperplanes in $\bbP^4$ defined by the Pascal construction.
 Intersecting with $H$, we obtain two sets $\Pi_1,\ldots,\Pi_5$ and $\Pi_1',\ldots,\Pi_5'$ in $H$. They cut out 
 twenty five lines $\ell_{ij} = \Pi_i\cap \Pi_j'$ in $H$. Without loss of generality, we may assume that the deleted lines are $\ell_{ii}$. This gives us $20$ lines on the surface $Q_H$. It is easy to see that
 the lines $\ell_{ij}$ and $\ell_{kl}$ intersect if and only if $i = k$ or $j = l$, or $(kl) = (ji).$ 
 Indeed, the deleted planes $H_i\cap H_i'$ lie in a hyperplane $K$; hence, for $i\ne j$, the planes 
 $H_i\cap H_i'$ and $H_j\cap H_j'$ meet along a line. This line is contained in $H_i\cap H_j'$ and in $H_j\cap H_i'$, 
 so $\ell_{ij}$ and $\ell_{ji}$ meet at its intersection point with $H$.
 So, each line intersects seven other lines, and we obtain a $7$-regular line graph of order $20$ 
 on $Q_H$. It is isomorphic to the graph with the set of vertices equal to the set $[1,5]\times [1,5]$ with the deleted diagonal. Two vertices 
$(a,b), (c,d)$ are adjacent if and only if  $a=c$, or $b=d$, or $(a,b)=(d,c)$.  
The characteristic polynomial of this graph is equal 
to 
$(t-7)(t+3)^6(t-2)^8(t+1)^5.$

It is a remarkable fact that a general hyperplane section of the Burkhardt quartic hypersurface contains a $12$-regular line graph of order $40$.
Although this fact can be deduced from the known configuration of planes and their intersection lines 
(the forty Jacobi planes and the 240 $\kappa$-lines in Baker's terminology), we give a more explicit construction 
of independent interest that allows us to compute the rank of the sublattice of the Picard lattice of the Burkhardt quartic surface 
spanned by the 40 lines. 
We will discuss this graph in Section \ref{sectburkhardt}.\end{example}

\section{The Witting configuration}\label{sectwitting}
Let $G = \PSp_4(3)$ be the finite symplectic group of $\bbF_3^4$ equipped with the standard symplectic form. It is a simple 
group isomorphic to the subgroup $W(E_6)'$ of index two of the Weyl group $W(E_6)$. It is also isomorphic to the finite unitary 
simple group 
$\PSU_4(2).$ The group $G$ admits an irreducible representation  $V_5$ of dimension $5$, and the group 
$2_\cdot G$ admits an irreducible linear 
representation $V_4$ of dimension $4$. We denote the projective space 
$\bbP(V_5)$ (resp. $\bbP(V_4)$) by 
$\bbP_{\Bu}^4$ (resp. $\bbP_{\Ma}^3$) and call it the \emph{Burkhardt space} (resp. the \emph{Maschke space}). Each of 
them is an irreducible projective representation of $G$.

The group $3\times 2_\cdot G$ of order $216\cdot 6! = 3|W(E_6)|$ acts in $V_4$ as a unitary reflection group 
(No 32 in the Shephard-Todd list), and the group $2\times G$ of order $72\cdot 6! = |W(E_6)|$ (not isomorphic to $W(E_6)$) acts in $V_5$ as a 
unitary reflection group No 33. They are commonly referred to as the Maschke and the Burkhardt linear groups, respectively. We will consider the corresponding projective linear groups 
and preserve the names. They are isomorphic to  $W(E_6)'$ and their order 
is $36\cdot 6! = 25920$.  

The complex unitary group No. 32 contains $80$ reflections of order $3$ with $40$ reflection hyperplanes. In the projective space 
$\bbP_\Ma$ they define $40$ cyclic groups of order $3$ of homologies, each fixing pointwise a plane $\Pi$ and an isolated point $x_\Pi$. The group leaves invariant 
a non-degenerate Hermitian form $H$ defining an antilinear duality in $V_4$ and an antilinear polarity in $\bbP_\Ma^3$. 
The point $x_\Pi$ is the pole of the reflection plane $\Pi$. For a reason that will become clear later, we say that 
$x_\Pi$ is a \emph{base point}.


The arrangement $\mathcal{A}$ of reflection hyperplanes in $\bbP_\Ma^3$ was computed by Alexander Witting \cite{Witting} (see also \cite{OrlikSolomon}, where it was done for all unitary reflection groups). 

Let us describe $\calW:= L(\calA)$. For any $\Pi\in \calW$, 
the stabilizer subgroup $G_\Pi$ acts on $\Pi$ with some kernel 
$K_\Pi$. The quotient group $N_\Pi = G_\Pi/K_\Pi$ acts on $\Pi$ as the projective unitary reflection group. 

Let $\calW_k$ be the set of $k$-dimensional $\Pi$ from $L(\calA)$. If $\Pi\in \calW_2$, then $K_\Pi$ is of order 3, and $N_\Pi$
 is the projective unitary reflection group No 25. It coincides with the 
Hessian group $\He_{216}$ of order 216 of projective automorphisms of $\Pi$ 
leaving the Hesse pencil of cubic curves invariant. 
It is isomorphic to $3^2:\mathrm{SL}(2,\bbF_3)$ \cite[Vol. 1, \S 3.1]{CAG}. We check $36\cdot 6!/40 = 3\cdot 216$. 


 There are two orbits of lines in $\Pi\in \calW_2$. 
The lines of the first (resp. second) orbit are fixed pointwise by subgroups of order 3 (resp. 2). The first 
set consists of 12 lines; the irreducible components of four 
triangles of lines which form reducible members of the Hesse pencil. We call them A-lines 
(Witting calls them Nebengeraden). 

The second set consists of 9 lines; they are dual, with respect to the invariant Hermitian form, 
to the base points of the pencil. In the standard coordinates of the Hesse pencil, the Hermitian form 
is $h = \sum z_i\bar{z}_i$.  We call them B-lines (Witting's Hauptgeraden). These lines are known as harmonic 
polar lines. The polar conic of a nonsingular member of the pencil with pole at a base point is equal to the 
union of the tangent line at the pole and the harmonic polar line.
Fixing a base point of the Hesse pencil defines a group law on a general member of the pencil, and the harmonic polar line is the Zariski closure of the set of nontrivial 2-torsion points of nonsingular members of the pencil. 

The pencil has 9 base points. We call them B-points (Witting's Hauptpunkte). 
Each B-point is the intersection point of four A-lines, and each A-line contains three B-points. 
This forms the famous Hesse configuration $(12_3,9_4)$. The dual points of A-lines are singular points of reducible members 
of the pencil. We call them A-points (Witting's Nebenpunkte and Barth \cite{Barth} called them Witting points)). Each B-line contains four A-points, and each A-point is contained in three B-lines. This forms the dual Hesse configuration $(9_4,12_3)$.

The union of A-lines and B-lines 
is a reducible curve of degree 21 whose set of singular points consists of 9 points of multiplicity 4 (B-points), 12 points of multiplicity 5 (A-points) and 36 double points. Each B-line intersects a triangle at its singular point and 
a point on the opposite side. 

Any A-line (resp. B-line) in a reflection plane will be called an A-line (resp. B-line) 
of the Witting configuration. The union of the set of A-lines and B-lines is the set $\calW_1$. Each A-line 
is contained in two reflection planes and each B-line is contained in four reflection planes. 
This defines the configurations of reflection planes and A-lines $(40_{12},240_2)$ and the configuration 
$(40_9,90_4)$ of reflection planes and B-lines.  The configuration of $240$ A-lines  (resp. $90$ B-lines)
and $40$ A-points is 
$(240_2,40_{12})$ (resp. $(90_4,40_9)$).

We claim that the zero-dimensional part $\calW_0$ consists of 40 A-points and 360 B-points.
In fact, for $\Pi,\Pi'\in \calW_2$, the point $x_\Pi$ is contained in $\Pi'$ if and only if 
$x_{\Pi'}\in \Pi$. Thus, each point $x_\Pi$ is contained in 12 reflection planes whose antidual point is an A-point in $\Pi$. This shows that the set of A-points coincides with the set of the points $x_\Pi,\Pi\in \calW_2$. 
In particular, there are 40 A-points in $\calW_0$. 

We claim that the cardinality of the set of B-points is equal to 360. In fact, each B-line $\ell$ in the Hesse configuration
of a reflection plane $\Pi$ contains four A-points $x_1,\ldots,x_4$ (vertices of the four triangle members of the Hesse pencil).
 The line $\ell$ intersects each plane $\Pi_i = x_i^\perp$ at some point $p_i$. This point is the pole in $\Pi_i$ of the
 B-line $\ell^\perp\subset \Pi_i$; hence, it is one of the nine B-points of $\Pi_i$. The point $p_i$ is contained in five reflection planes:
 the four planes containing $\ell$ and the plane $\Pi_i$. However, $p_i$ is a B-point of only one of them, namely of $\Pi_i$.
 In each of the four planes containing $\ell$, the point $p_i$ is a double point of the arrangement of $21$ lines 
 from above. 
 Thus, each B-line contains four B-points, each B-point lies on a unique
 B-line, and we obtain $90\cdot 4 = 40\cdot 9 = 360$ B-points. Each reflection plane contains $45$ of them
 ($9$ B-points of the plane and $36$ intersection points of its A-lines and B-lines), so the set $\calW_2$ and the set of
 B-points form a configuration $(40_{45},360_5)$.

We choose the coordinates $(z_1,\ldots,z_4)$ in $\bbP_\Ma^3$  such that the Hermitian form $H$ is diagonal
$\sum z_i\bar{z}_i$. 
 The union of the 40 reflection planes is defined by the polynomial 
$$
\Phi_{40} = z_1z_2z_3z_4P_1P_2P_3P_4,
$$
where
\[
\begin{aligned}
P_1 &= (z_2^3+z_3^3+z_4^3)^3-27z_2^3z_3^3z_4^3,\\
P_2 &= (z_1^3+z_3^3-z_4^3)^3+27z_1^3z_3^3z_4^3,\\
P_3 &= (z_1^3-z_2^3+z_4^3)^3+27z_1^3z_2^3z_4^3,\\
P_4 &= (z_1^3+z_2^3-z_3^3)^3+27z_1^3z_2^3z_3^3.
\end{aligned}
\]
Each $V(P_i)$ is the union of three triangles (nine planes) from the Hesse pencil $\calH_i$ in coordinates $z_j, j\ne i$. 
For example, 
$$P_1 = \prod_{i=0}^2(z_2^3+z_3^3+z_4^3-3\rho^iz_2z_3z_4), \quad \rho = e^{2\pi i/3},$$
where each factor defines a triangle of lines from the Hesse pencil $\calH$ in the plane $z_{1} = 0$ (see, for example, 
\cite[Vol. 1, \S 1.3]{CAG}). 

This gives us the equations of the set $\calW_2$ of reflection planes: the four coordinate planes 
$(0k)\colon z_k = 0$, $k = 1,2,3,4$, and the following $36$ planes:
\begin{center}
\small
\def\R#1#2{(#1):\;$#2=0$}
\renewcommand{\arraystretch}{1.2}
\begin{tabular}{@{}l@{\hspace{0.8em}}l@{\hspace{0.8em}}l@{}}
\R{11}{z_2+z_3+z_4} & \R{12}{z_2+\rho z_3+\rho^2 z_4} & \R{13}{z_2+\rho^2 z_3+\rho z_4}\\
\R{14}{\rho z_2+z_3+z_4} & \R{15}{z_2+\rho z_3+z_4} & \R{16}{z_2+z_3+\rho z_4}\\
\R{17}{\rho^2 z_2+z_3+z_4} & \R{18}{z_2+\rho^2 z_3+z_4} & \R{19}{z_2+z_3+\rho^2 z_4}\\[6pt]
\R{21}{z_1+z_3-z_4} & \R{22}{z_1+\rho z_3-\rho^2 z_4} & \R{23}{z_1+\rho^2 z_3-\rho z_4}\\
\R{24}{\rho z_1+z_3-z_4} & \R{25}{z_1+\rho z_3-z_4} & \R{26}{z_1+z_3-\rho z_4}\\
\R{27}{\rho^2 z_1+z_3-z_4} & \R{28}{z_1+\rho^2 z_3-z_4} & \R{29}{z_1+z_3-\rho^2 z_4}\\[6pt]
\R{31}{-z_2+z_1+z_4} & \R{32}{-z_2+\rho z_1+\rho^2 z_4} & \R{33}{-z_2+\rho^2 z_1+\rho z_4}\\
\R{34}{-\rho z_2+z_1+z_4} & \R{35}{-z_2+\rho z_1+z_4} & \R{36}{-z_2+z_1+\rho z_4}\\
\R{37}{-\rho^2 z_2+z_1+z_4} & \R{38}{-z_2+\rho^2 z_1+z_4} & \R{39}{-z_2+z_1+\rho^2 z_4}\\[6pt]
\R{41}{z_2-z_3+z_1} & \R{42}{z_2-\rho z_3+\rho^2 z_1} & \R{43}{z_2-\rho^2 z_3+\rho z_1}\\
\R{44}{\rho z_2-z_3+z_1} & \R{45}{z_2-\rho z_3+z_1} & \R{46}{z_2-z_3+\rho z_1}\\
\R{47}{\rho^2 z_2-z_3+z_1} & \R{48}{z_2-\rho^2 z_3+z_1} & \R{49}{z_2-z_3+\rho^2 z_1}
\end{tabular}
\end{center}

Now we know that each reflection plane $\Pi_i$ contains the dual pair of Hesse configurations. This means 
that $\Pi_i$ contains an orbit of $12$ lines (A-lines)  and the orbit of $9$ lines (B-lines), and also the orbit 
of $12$ A-points (dual to A-lines), and the orbit of 9  B-points (dual to B-lines).

For example, the coordinate plane $z_1 = 0$ contains the following sets:
\begin{enumerate}
\item A-lines: 
\begin{eqnarray*} 
&&z_1 = z_i = 0,\ i = 2,3,4,\\  
&&z_1 = z_2+\rho^i z_3+\rho^{2i}z_4 = 0, \ i = 0, 1, 2, \\
&&z_1 = \rho^iz_2+z_3+z_4 = 0,\ z_1 =z_2+\rho^i z_3+z_4 = 0, \  z_1 = z_2+z_3+\rho^i z_4 = 0, \quad i\ne 0.
\end{eqnarray*}
\item B-lines:
$$z_1 = z_3-\rho^{i}z_4 = 0,\quad   z_1 = z_2-\rho^{i}z_4 = 0,\quad z_1=z_2-\rho^i z_3 = 0, \quad i = 0, 1, 2.$$
\item A-points: 
$$[0,1,0,0],\quad [0,0,1,0],\quad [0,0,0,1],$$ 
$$[0,1,\rho^{i},\rho^{-i}], \quad [0,\rho^{i},1,1],\quad  [0,1,\rho^{i},1],\quad  [0,1,1,\rho^{i}].$$
\item B-points: 
$$[0,0,1,-\rho^{i}], \quad [0,1,0,-\rho^{i}], \quad [0,1,-\rho^{i},0].$$
\end{enumerate}

 Recall that the $40$ base points are the poles of the $40$ reflection planes. Their coordinates 
 are:
 \begin{equation}\label{poles}
\begin{split}
&[1,0,0,0], \quad [0,1,0,0], \quad [0,0,1,0], \quad [0,0,0,1],\\
& [0, 1, \rho^i, \rho^j], \quad  [1, 0, \rho^i, -\rho^j], \quad
 [1, -\rho^i, 0, \rho^j], \quad [1, \rho^i, -\rho^j,  0], 
\end{split}
\end{equation}
where $i,j\in \{0,1,2\}$.
 
 Let $x_\Pi$ be a base point, which is dual to a reflection plane $\Pi$.
 The dual of an A-line or a B-line in this plane is a line containing $x_\Pi$. 
 Similarly, we get that the duals of A-points and B-points are 
 planes containing $x_\Pi$. They coincide with the span of $x_\Pi$ and the dual line in $\Pi$.
 
 Since the A-points are the base points, the planes dual to them are the $40$ reflection planes, and we get an orbit
 of $360$ planes dual to the orbit of $360$ B-points. The sets of $240$ A-lines and $90$ B-lines are invariant under the
 antiduality.
 
 We know that each B-line lies in four reflection planes. Therefore, a pair of dual B-lines contains 
 eight poles, four on each line. This shows that we have $9\cdot 40/8 = 45$ pairs of dual B-lines.
 
 Any A-line is the intersection of two reflection planes. By duality, any A-line contains two base points.

 \section{The Burkhardt-Coble map}\label{sectBC}

Burkhardt constructed an explicit rational map of degree $6$, which is equivariant with respect to the action of $G$
$$f_{\Co}:\bbP_{\Ma}^3 \dasharrow \bbP_{\Bu}^4.$$
\cite[p.~337]{Burkhardt2}. His explicit formula for this map was corrected by Coble \cite[page 358]{Coble}, 
who studied this map in detail.\footnote{For the unknown reason, Barth \cite{Barth} calls this map the Steiner map.}
\beq\label{mb}
\begin{aligned}
\alpha_0& =  z_1z_2z_3z_4,\\
\alpha_1 & = -z_1(z_2^3+z_3^3+z_4^3),\\
\alpha_2 & = z_2(z_1^3+z_3^3-z_4^3),\\
\alpha_3 & = z_3(z_1^3-z_2^3+z_4^3),\\
\alpha_4 & = z_4(z_1^3+z_2^3-z_3^3).
\end{aligned}
\eeq
The image of the map coincides with the Burkhardt quartic hypersurface $\calB_4$, the unique $G$-invariant quartic hypersurface in $\bbP_{\Bu}^4$. Its equation is 
\beq\label{eqcoble1}
27\alpha_0^4+\alpha_0(\alpha_1^3+\alpha_2^3+\alpha_3^3+\alpha_4^3)+\alpha_1\alpha_2\alpha_3\alpha_4 = 0.
\eeq
After a scaling, this coincides with the original equation 
found by Burkhardt \cite[p. 208]{Burkhardt}.
Burkhardt (see also \cite{Coble}) also showed that the equation can be reduced to the symmetric form:
\beq\label{cobleeq2}
s_1(x_1,\ldots,x_6) = s_4(x_1,\ldots,x_6) = 0,
\eeq
where $s_k$ are elementary symmetric functions. After the linear change of variables
$$x_1 = y_0+y_1+y_4,\  x_2 = y_0+\rho y_1+\rho^2y_4,\ x_3 = y_0+\rho^2 y_1+\rho y_4,$$
$$x_4 = -(y_0+y_2+y_3),\  x_5 = -(y_0+\rho y_2+\rho^2y_3),\ x_6 = -(y_0+\rho^2 y_2+\rho y_3),$$
we obtain the equation
$$y_0^4-y_0(y_1^3+y_2^3+y_3^3+y_4^3)+3y_1y_2y_3y_4 = 0.
$$ 
This transforms to the equation \eqref{eqcoble1} by replacing $\alpha_0$ with $-y_0/3$. The reverse change of variables is 
$$y_0 = x_1+x_2+x_3,\  y_1 = x_1+\rho^2 x_2+\rho x_3,\ y_2 = -(x_4+\rho^2 x_5+\rho x_6),$$
$$y_3 = -(x_4+\rho x_5+\rho^2 x_6),\  y_4 = x_1+\rho x_2+\rho^2 x_3.$$
(see \cite[\S 13]{Baker}).

In the natural action of $W(E_6)$ on the root system of type $E_6$, the 
symmetric subgroup $\frakS_6$ of symmetries of $\calB_4$ 
is different from the Weyl subgroup of the root subsystem of type $A_5$. 
It is the intersection of $W(E_6)'$ with the stabilizer $W(A_5)\times W(A_1)$ of a double-six, 
and it is generated by $\mathfrak{A}_6 = W(A_5)\cap W(E_6)'$ (or already by $\mathfrak{A}_5$) and 
the involution $w_0$ that transforms a Weyl chamber to its opposite. The involution $w_0$ is of type 2A. 
It interchanges the two sixes and permutes the six pairs of lines of the double-six as an odd permutation of 
type $(12)(34)(56)$, whereas on the coordinates $x_1,\ldots,x_6$ it acts as a transposition; the two 
actions of $\frakS_6$ on six letters differ by the outer automorphism of $\frakS_6$.

The subgroup $\frakS_6$ is a maximal subgroup of $W(E_6)'$ of index 36. The group also contains a maximal subgroup of index $45$ and two maximal subgroups of index $40$. The subgroup of index 45 
is the stabilizer subgroup of a singular point of $\calB_4$. In the coordinates $x_1,\ldots,x_6$, the singular points 
are the two orbits of $\frakS_6$ represented by the points
$$[1,1,\rho,\rho,\rho^2,\rho^2], \quad [1,-1,0,0,0,0].$$
The dual hyperplanes 
$$\Pi_{ij,kl,mn} = V(x_i+x_j+\rho(x_k+x_l)+\rho^2(x_m+x_n)), \quad \Pi_{ij} = V(x_i-x_j) $$
are the 45 reflection hyperplanes.

In coordinates $(y_0,y_1,y_2,y_3,y_4)$, $18$ singular points are the points obtained from the point  
$[0,1,0,0,-\rho^a]$ by permuting the last four coordinates, 
and $27$ points $[1,y_1,y_2,y_3,y_4]$ with $y_1^3=y_2^3=y_3^3 = y_4^3 = 1, y_1y_2y_3y_4 = 1$.

The degree of $f_\Co$ is equal to 6.
Indeed, the preimage of a general line in $\bbP_\Bu^4$ is the intersection of three quartic surfaces, hence, consists 
of 64 points; forty of them are base points. 
The remaining set of 24 points is the union of the preimages of four points in $\calB_4$. Thus, the degree equals 6.
Each B-line in a reflection plane $\Pi$ contains four base points; hence, 
it is blown down to a singular point of the Burkhardt quartic $\calB_4$. We have $45$ dual pairs of B-lines; 
they are blown down to the 45 singular points of 
$\calB_4$. Moreover, the $36$ B-lines contained in the union of the coordinate planes are mapped to the 18 
 singular points of type $[0,0,0,\rho^a,-1]$. 
 
Each A-line contains two base points. The restriction of $f_\Co$ to the line is a map of degree two onto a line in $\calB_4$.
This confirms the known fact about $\calB_4$: each $j$-plane intersects 12 other $j$-planes.

\vskip6pt

The restriction of the map $f_\Co$ to a reflection plane $\Pi$ defines 
a rational map 
$\Phi_\Pi:\Pi\to \Pi'$, where $\Pi'$ is a Jacobi plane in $\calB_4$. The map 
$\Phi_\Pi$ is given by the net $\mathcal{N}$  of plane quartic curves vanishing at $12$ A-points. 
The degree of the map equals $4$. The Jacobi plane $\Pi'$ 
contains a Hesse configuration of 12 $\kappa$-lines and $9$ B-points, which are the singular points of $\calB_4$ contained in $\Pi'$. 
It also contains $12$ A-points and $9$ B-lines. The map $\Phi_\Pi$ is not defined at twelve A-points and blows down the nine 
B-lines in the plane to nine B-points in the Jacobi plane $\Pi'$.

The rational map $\Phi_\Pi$ commutes with the rational maps 
$\Pi\dasharrow \bbP^1$ and $\Pi'\dasharrow \bbP^1$ defined by the Hesse pencils in $\Pi$ and $\Pi'$ defining a commutative 
diagram of rational maps:
$$
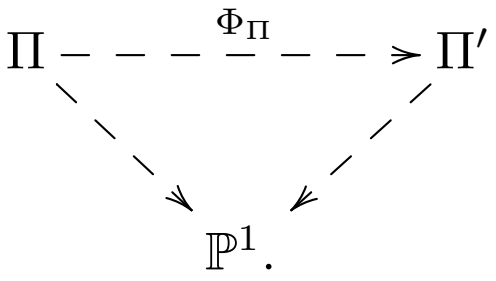
\xymatrix{\Pi\ar@{-->}[dr]\ar@{-->}[rr]^{\Phi_\Pi}&&\Pi'\ar@{-->}[dl]\\
&\bbP^1.&}
$$
The map $\Phi_\Pi$ sends A-points in $\Pi$ (the indeterminacy points of the map) to 
 A-lines in $\Pi'$ and B-lines in $\Pi$ to B-points in $\Pi'$. It can be thought of as a rational map 
 exchanging 
 the Hesse configuration $(12_3,9_4)$ with its dual Hesse configuration $(9_4,12_3)$.

 \begin{remark} Blowing up the set of B-points in $\Pi$ and the set of B-points in 
 $\Pi'$, we obtain 
elliptic surfaces $f:X\to \bbP^1$ and $f': X'\to \bbP^1$. Let $X^\dag$ and $X'{}^\dag$ be the sets of 
nonsingular points of fibers of $f$ and $f'$. Fixing the zero section defined by a B-point $x_0$ in $\Pi$ and 
its image 
a B-point in $\Pi'$, we obtain a morphism $\phi^\dag:X^\dag\to X'{}^\dag$ of group schemes 
$\phi^\dag:X^\dag/\bbP^1\to X'{}^\dag/\bbP^1$.
 It is not difficult to see 
that it coincides with the multiplication by $2$ in each fiber of $X^\dag$ and $X'{}^\dag$.
Although the restriction of $\phi^\dag$ to irreducible fibers is a Galois map with the Galois group 
$(\bbZ/2\bbZ)^2$, the map $\phi^\dag$ is not a Galois map 
 but the quotient map by the finite group scheme $X^\dag[2]$ of $2$-torsion sections of $X^\dag$.
The group scheme $X^\dag[2]$ is equal to the union of the zero-section of $f^\dag$ and the proper transform of 
the B-line equal to the harmonic polar at the point $x_0$.
  
 The morphism $\phi^\dag$ extends to a regular morphism $\phi:Y\to X'$ from the surface 
 $Y$ obtained by blowing up the singular points 
 of fibers of $f$ (A-points in $\Pi$). The composition  $Y\to X'\to \bbP^1$ is 
 a non-minimal elliptic surface with 
 four hexagons as singular fibers. The preimage of an irreducible 
 component of a singular fiber of $f':X'\to \bbP^1$ is the union of the opposite sides of the hexagon; one side is a $(-4)$-curve and the opposite side is a $(-1)$-curve.
 The morphism $\phi$ ramifies at $(-1)$-curves contained in fibers of $Y\to \bbP^1$. We check the formula for the 
 Euler-Poincar\'e characteristic of a finite cover of smooth surfaces 
 $e(Y) = 24 = 4e(X')-2\cdot 12 = 48-24 = 24.$
 
 \end{remark}
 
\begin{remark} The rational map $\Phi_\Pi:\bbP^2\dasharrow \bbP^2$ is well known in complex dynamics as the
 Desboves map \cite{Desboves}. It is a famous example of a rational self-map of degree four with an 
 invariant smooth curve of genus one. It is a part of the \emph{Desboves family} or rational maps of the plane given by the formulas
 $$ (x,y,z)\mapsto (x(y^3-z^3+\Phi,y(z^3-x^3+b\Phi,z(x^3-y^3+c\Phi),$$
 where $\Phi = x^3+y^3+z^3$. It is a regular map unless the parameters satisfy
 $$abc(a+b+c)(a+1-b)(b+1-c)(c+1-a) = 0.$$
 Its complex dynamics were first studied in \cite{BonifantDabija} and \cite{Bonifant}.  
 
 \end{remark}

A hyperplane in $\bbP_{\Bu}^4$ containing four $j$-planes is called a \emph{Steiner hyperplane}.  Its preimage must 
contain four reflection planes.
In agreement with \cite{Todd}, the set of Steiner hyperplanes is the union of the sets of $13$ and $27$ hyperplanes. 
The thirteen Steiner hyperplanes 
contain the images of four reflection planes, with one of them being a coordinate plane, 
and also the image of the coordinate tetrahedron. These are the tetrahedra 
$ V(z_1z_2z_3z_4)$ and 
\[
\begin{split}
&V(3\alpha_0+\rho^k\alpha_1) = V(z_1(z_2^3+z_3^3+z_4^{3}-3\rho^{-k}z_2z_3z_4)),\\
& V(3\alpha_0+\rho^k\alpha_2) = V(z_2(z_1^3+z_3^3-z_4^{3}+3\rho^{-k}z_1z_3z_4)),\\
& V(3\alpha_0+\rho^k\alpha_3) = V(z_3(z_1^3-z_2^3+z_4^{3}+3\rho^{-k}z_1z_2z_4)),\\
& V(3\alpha_0+\rho^k\alpha_4) = V(z_4(z_1^3+z_2^3-z_3^{3}+3\rho^{-k}z_1z_2z_3)).
\end{split}
\]
The remaining twenty-seven Steiner hyperplanes
contain the images of four reflection planes, none of which is a coordinate plane. 
They define the tetrahedra 
{\footnotesize \[
\begin{split}
&V(3\alpha_0+\rho^i\alpha_1+\rho^j\alpha_2+\rho^k\alpha_3+\rho^l\alpha_4),\quad i+j+k+l\equiv 0 \bmod 3, \\ &= V((\rho^jz_2+\rho^kz_3+\rho^lz_4)(\rho^iz_1+\rho^kz_3-\rho^lz_4)(\rho^iz_1-\rho^jz_2+
\rho^lz_4)(\rho^iz_1+\rho^jz_2-\rho^kz_3)).
\end{split}
\]}

The following is the list of 40 four-tuples 
of reflection planes contained in the preimage of a Steiner hyperplane.
\begin{center}
\small
\def\T#1#2#3#4#5{\makebox[1.4em][r]{#1:}\ (#2), (#3), (#4), (#5)}
\renewcommand{\arraystretch}{1.2}
\begin{tabular}{@{}l@{\hspace{1.8em}}l@{\hspace{1.8em}}l@{}}
\T{1}{01}{11}{12}{13} & \T{2}{01}{14}{15}{16} & \T{3}{01}{17}{18}{19}\\
\T{4}{02}{21}{22}{23} & \T{5}{02}{24}{25}{26} & \T{6}{02}{27}{28}{29}\\
\T{7}{03}{31}{32}{33} & \T{8}{03}{34}{35}{36} & \T{9}{03}{37}{38}{39}\\
\T{10}{04}{41}{42}{43} & \T{11}{04}{44}{45}{46} & \T{12}{04}{47}{48}{49}\\
\multicolumn{3}{c}{\T{13}{01}{02}{03}{04}}\\[6pt]
\T{14}{11}{21}{31}{41} & \T{15}{11}{24}{35}{46} & \T{16}{11}{27}{38}{49}\\
\T{17}{12}{26}{32}{47} & \T{18}{12}{22}{39}{45} & \T{19}{12}{28}{34}{42}\\
\T{20}{13}{23}{36}{48} & \T{21}{13}{25}{37}{43} & \T{22}{13}{29}{33}{44}\\
\T{23}{14}{21}{34}{44} & \T{24}{14}{24}{39}{48} & \T{25}{14}{27}{32}{43}\\
\T{26}{15}{23}{38}{42} & \T{27}{15}{25}{31}{45} & \T{28}{15}{29}{35}{47}\\
\T{29}{16}{22}{33}{49} & \T{30}{16}{26}{36}{41} & \T{31}{16}{28}{37}{46}\\
\T{32}{17}{21}{37}{47} & \T{33}{17}{24}{33}{42} & \T{34}{17}{27}{36}{45}\\
\T{35}{18}{22}{35}{43} & \T{36}{18}{26}{38}{44} & \T{37}{18}{28}{31}{48}\\
\T{38}{19}{23}{32}{46} & \T{39}{19}{25}{34}{49} & \T{40}{19}{29}{39}{41}
\end{tabular}
\end{center}
We can deduce from this list that each reflection plane $(kj)$ contains 12 A-lines. For example, $(11)$ contains 12 A-lines cut out by the planes 
$$(01),\ (12),\ (13),\ (21),\ 
 (31),\ (41),\ (24),\ (35),
  (46),\ (27),\ (38),\ (49). $$
It also contains nine B-lines cut out by the planes 
$$(02),(03),(04),(22),(23),(32),(33),(42),(43).$$

Each A-line is equal to the intersection of two reflection planes from one of the four-tuples from above. This gives the list 
of $40 \binom{4}{2} = 240$ A-lines.

The set of 90 B-lines consists of 36 lines lying in the coordinate hyperplanes and 54 lines equal to the intersection of reflection planes $(1j)\cap (4k)$, where $j,k = 1,\ldots,9$, except, for each $j$, the triple of $k$'s such that $(1j)\cap (4k)$ is an A-line. Such a line is contained 
in four reflection planes $(1j),(4k)$ and the planes $(2m), (3n)$ obtained by eliminating $z_1$ and $z_4$ from the equations 
of $(1j)$ and $(4k)$.

We check that two B-lines are mapped by the map $f_\Co$ to the same singular point of $\calB_4$ if and only if 
the lines are orthogonal with respect to the Hermitian form. This gives us $18 = 36/2$ singular points 
of type $[0,0,1,-\rho^i,0]$ and $27 = 54/2$ points of type $[1,\rho^a,\rho^b,\rho^c,\rho^d]$ with 
$a+b+c+d = 0\mod 3$, where we use the coordinates $(y_0,\ldots,y_4)$ in $\bbP_\Bu^4$.

 \section{A desmic quartic surface and its \texorpdfstring{$6$}{6}-fold cover}\label{sectdesmic}
A \emph{desmic quartic surface} is an irreducible member of a pencil of quartic surfaces that 
contains three tetrahedra as its members (a desmic pencil).  All members except the tetrahedra are 
irreducible and contain 12 ordinary double points.
They also contain 16 lines, which together with the singular points form a configuration $(16_3,12_4)$. A desmic 
quartic surface is birationally isomorphic 
to the Kummer surface of the self-product of an elliptic curve. All desmic pencils are projectively isomorphic. The 
group of projective automorphisms leaving invariant the desmic pencil is of order $576$. It is isomorphic 
to the quotient of the Weyl group $W(F_4)$ of the root system of type $F_4$ modulo its central involution $w_0$. This quotient 
contains a normal subgroup isomorphic to $2^2\rtimes \frakS_4$. It acts identically on the base of the pencil.
The quotient group is isomorphic to $\frakS_3$. It acts faithfully on the base, permuting the three tetrahedra. 
Its special orbits are the desmic surfaces birationally isomorphic to the Kummer surface of the self-product 
of the elliptic curves with complex multiplication by 
$\bbZ[\sqrt{-1}]$ and $\bbZ[\rho]$. We refer for all these facts to \cite{DolgachevKondo}.

Recall that the group $N_\Pi$ of a reflection hyperplane in $\bbP_\Bu^4$ is a subgroup of index $2$ of a projective unitary reflection group No 28 in the Shephard-Todd list, isomorphic to $W(D_4)/(w_0):3$. It follows that the intersection 
$\calB_4\cap \Pi$ is a $12$-nodal quartic surface that admits a group of projective symmetries isomorphic to $W(D_4)/(w_0):3$. 
It is natural to guess that the surface is a desmic quartic surface.
Baker proves this  by choosing new coordinates $(\xi_1,\ldots,\xi_5)$ such that 
$$\begin{pmatrix}x_1\\
x_2\\
x_3\\
x_4\\
x_5\\
x_6\end{pmatrix} = \begin{pmatrix}1&1&1&1&1&1\\
1&\rho^2&\rho&\rho^2&1&\rho\\
1&\rho&\rho^2&1&\rho^2&\rho\\
1&1&\rho&\rho&\rho^2&\rho^2\\
1&\rho^2&\rho^2&\rho&\rho&1\\
1&\rho&1&\rho^2&\rho&\rho^2\end{pmatrix}\cdot \begin{pmatrix}0\\
\xi_1\\
\xi_2\\
\xi_3\\
\xi_4\\
\xi_5\end{pmatrix}
$$
The equation of the Burkhardt quartic hypersurface becomes
$$\xi_1^2\xi_2^2+\xi_2^2\xi_4^2+\xi_4^{2}\xi_5^2+\xi_3^2\xi_5^2+\xi_1^2\xi_3^2+
\rho(\xi_1^2\xi_4^2+\xi_2^2\xi_5^2+\xi_3^{2}\xi_4^2+\xi_1^2\xi_5^2+\xi_2^2\xi_3^2) = 0.
$$
(see \cite[p. 49]{Baker}).
After scaling,
$$(x,y,z,w,t) = (\rho^2\xi_1, \rho^2\xi_2,\xi_3, \xi_4, \xi_5),$$
the equation becomes
\beq
(y^2z^2+x^2w^2)+\rho(x^2y^2+z^2w^2)+\rho^2(x^2z^2+y^2w^2)+t^2(x^2+y^2+z^2+w^2) = 0.
\eeq
The section by $V(t)$ defines the desmic surface from the desmic pencil 
$$a(x^2+y^2)(z^2+w^2)+b(x^2+w^2)(y^2+z^2)+c(x^2+z^2)(y^2+w^2) = 0, \quad a+b+c = 0.$$
The three tetrahedra correspond to the parameters $(a,b,c) = (1,-1,0)$, $(1,0,-1)$, $(0,1,-1)$ 
(see \cite{DolgachevKondo}). The desmic surface corresponds to the parameters 
$(a,b,c) = (1,\rho,\rho^2)$, $(1,\rho^2,\rho)$.
The hyperplane $V(t)$ corresponds to the reflection hyperplane 
$$V(\xi_5) = V(x_1+x_5+\rho^2(x_2+x_3)+\rho(x_4+x_6)).$$

\vskip6pt
Let us look at the preimage $X$ of a desmic surface $Y$ in the Maschke space. 
For example, let us take the reflection hyperplane $x_2-x_3=0$. In the 
coordinates $(y_0,\ldots,y_4)$, the equation becomes  $y_1-y_4 = 0$, and the equation of the desmic quartic surface is
$$ y_0^4-y_0(2y_1^3+y_2^3+y_3^3)+3y_1^2y_2y_3 = 0.$$
It contains 12 singular points
\beq
[0,0,\rho^a,-1], \ [1,\rho^{a+b},\rho^a,\rho^b].
\eeq
Its preimage in $\bbP_\Ma^3$ is the quartic surface $X$ given by the equation
\beq\label{eqndesmic}
\alpha_4-\alpha_1 = z_4(z_1^3+z_2^3-z_3^3)+z_1(z_2^3+z_3^3+z_4^3) = 0.
\eeq

The surface $X$ contains 16 A-lines and 24  B-lines. They are given by the following equations
\begin{enumerate}
\item A-lines
\begin{equation*}
\def\no#1{{\scriptstyle#1}\colon}
\def\sp{\ \,}
\scalebox{0.9}{$\alignedat6
\no{(Ak)} (1k)\cap (4k),\quad k = 1,\ldots, 9,\quad \no{(A10)} V(z_1,z_4),\qquad \qquad\qquad\qquad\qquad\qquad\\ 
 \no{(A11)} (22)\cap (23) = V(z_1+z_4,z_3+z_4), \quad \no{(A12)} (32)\cap (33) = V(z_1-z_4,z_2+z_4)\\
\no{(A13)} (27)\cap (29) = V(z_1+z_4,z_3+\rho z_4), \quad \no{(A14)} (38)\cap (39) = V(z_1-z_4,z_2+\rho z_4)\\
\no{(A15)} (24)\cap (26) = V(z_1+z_4,z_3+\rho^2 z_4), \quad \no{(A16)} (35)\cap (36) = V(z_1-z_4,z_2+\rho^2 z_4).
 \endalignedat$}
\end{equation*}
\item B-lines
\begin{equation*}
\def\no#1{{\scriptstyle#1}\colon}
\def\sp{\ \,}
\scalebox{0.9}{$\alignedat6
\no{(B1)} (11)\cap (42),\quad \no{(B2)} (11)\cap (43), \quad \no{(B3)} (12)\cap (41),\\
\no{(B4)} (12)\cap (43), \quad \no{(B5)} (13)\cap (41), \quad \no{(B6)} (13)\cap (42),\\
 \no{(B7)} (14)\cap (45), \quad \no{(B8)} (14)\cap (46), \quad \no{(B9)} (15)\cap (44),\\
\no{(B10)} (15)\cap (46), \quad \no{(B11)} (16)\cap (44),\quad
\no{(B12)} (16)\cap (45), \\
 \no{(B13)} (17)\cap (48),\quad
\no{(B14)} (17)\cap (49), \quad \no{(B15)} (18)\cap (47),\\
\no{(B16)} (18)\cap (49), \quad \no{(B17)} (19)\cap (47),\quad \no{(B18)} (19)\cap (48),\\
L_{1i}= V(z_1,z_2-\rho^iz_3), \  L_{2i} = V(z_4,z_3+\rho^iz_2), i=0,1,2. 
 \endalignedat$}
\end{equation*}
\end{enumerate}
To find these lines, we rewrite the equation of the surface $X$ as
\[\begin{split}
&z_1(z_2^3+z_3^3+z_4^3)+z_4(z_1^3+z_2^3-z_3^3)\\
&= z_1(z_2^3+z_3^3+z_4^3-3\rho^iz_2z_3z_4)+z_4(z_1^3+z_2^3-z_3^3+3\rho^iz_1z_2z_3) = 0.
\end{split}
\]
It follows that the line given by a factor of $z_2^3+z_3^3+z_4^3-3\rho^iz_2z_3z_4$ and a factor 
of $z_1^3+z_2^3-z_3^3+3\rho^iz_1z_2z_3$ is contained in the surface. This gives 27 lines 
$(A1)-(A9)$ and $(B1)-(B18)$. We find which of them is an A-line or a B-line by checking the number of base points lying in the line.

Since a desmic quartic surface contains $12$ singular points, and two B-lines are mapped to the same singular point of 
$\calB_4$, we must find the remaining $13$ lines.

To do this, we consider the pencil
\beq\label{pencil}
V(z_1+tz_4)\cap X.
\eeq
The reducible members of the pencil correspond to the parameters 
$t = 0,\infty,\pm 1,\pm \sqrt{-1}$. They are of type IV in Kodaira's notation or 
$\tilde{A_2}^*$ in the Dynkin diagram's notation. The parameters $t = 0,\infty$ define the lines 
$L_{1i},L_{2i}$. 
The parameters $t = 1,-1$ define the six A-lines (A11)-(A16).

The parameters $t = \pm \sqrt{-1}$ define another six lines 
\beq\label{parasite}
z_1+tz_4 = z_2-\zeta z_3 = 0,\quad t = \pm\sqrt{-1},\ \zeta^3 = t.
\eeq
However, they are neither A-lines nor B-lines. We call them \emph{parasitic lines}. 
The Burkhardt-Coble map maps the lines to rational quartic curves on $\calB_4$. 
We will return to these lines in the last section.

The last A-line is the line $(A10) = V(z_1,z_4)$. It is a 3-section of the elliptic pencil \eqref{pencil}.

So, we have found 46 lines on the surface. They are 24 B-lines, 16 A-lines, and 6 parasitic lines. 
However, the surface contains 18 more lines (see Section \ref{schur}).

By computing the intersections of B-lines and A-lines, we found the following:
\begin{enumerate}
\item $16$ A-lines define a $6$-regular line graph of order $16$. Its characteristic polynomial is equal to 
$(t-2)^{6}(t-6)(t+2)^{9}$. 
\item $24$ B-lines define an $8$-regular line graph of order 24. Its characteristic polynomial is equal to
$t^9(t-2)^8(t-8)(t+4)^6$. 
\item The sets of A-lines and the set of B-lines form a configuration of type $(16_6,24_4)$.
\item The set of $40$ A-lines and B-lines define a strongly regular graph with parameters $(40,12,2,4)$. Its 
characteristic polynomial is equal to 
$(t-2)^{24}(t-12)(t+4)^{15}$. It is isomorphic to the collinearity graph of the generalized quadrangle $Q(4,3)$, 
the dual of $W(3)$ (see Remark \ref{remdual}).
\end{enumerate}

\begin{remark}\label{fermat} The line graph of A-lines is isomorphic to the line graph of 16 lines on the Fermat quartic surface. 
The adjacency matrix of the latter is 
$$\begin{pmatrix}J_4&I_4&I_4&I_4\\
I_4&J_4&I_4&I_4\\
I_4&I_4&J_4&I_4\\
I_4&I_4&I_4&J_4\end{pmatrix},
$$
where $J_4$ is the adjacency matrix of the complete graph $K(4)$ and $I_4$ is the identity matrix.
We obtain the same matrix if we put the following order on the set of 16 A-lines:
\[
\renewcommand{\arraystretch}{1.2}
\begin{array}{@{}l@{\hspace{2em}}l@{\hspace{2em}}l@{\hspace{2em}}l@{}}
(11)\cap (41), & (22)\cap (23), & (14)\cap (44), & (17)\cap (47),\\
(18)\cap (48), & (27)\cap (29), & (12)\cap (42), & (16)\cap (46),\\
(32)\cap (33), & V(z_1,z_4),    & (35)\cap (36), & (38)\cap (39),\\
(15)\cap (45), & (24)\cap (26), & (19)\cap (49), & (13)\cap (43).
\end{array}
\]
The Fermat graph is isomorphic to the graph with the set of vertices $(i,j), i,j\in [1,4]$ and 
the edges connecting two vertices with equal $i$ or $j$ (in the terminology of graph theory,
it is the \emph{rook graph} $K_4\square K_4$). It is a strongly regular graph with parameters $(16,6,2,2)$. It follows that 
the symmetry group of the Fermat graph is isomorphic to $(\frakS_4\times \frakS_4):2$, where $\frakS_4\times \frakS_4$ acts by permutations of $i$'s and $j$'s. Recall that the group 
of projective automorphisms of the  Fermat quartic $V(x^4+y^4+z^4+w^4)\subset \bbP^3$ is the semi-direct product $4^3:\frakS_4$, where the normal subgroup acts by 
scaling the coordinates and the quotient group permutes the coordinates. The sixteen lines can be chosen to be the irreducible components of 
 $V(x^4+y^4,z^4+w^4)$. The subgroup of projective automorphisms of the quartic leaving this set invariant 
 is isomorphic to $4^3:D_8$, where $D_8\subset \frakS_4$ is isomorphic to the dihedral group of order $8$. It acts on the set of lines with the kernel isomorphic to the cyclic 
 group of order 4. So, only the subgroup $4^2:D_8$ of the group of symmetries of the graph is realized by automorphisms of the surface.
  On the other hand, the group of symmetries 
realized by projective automorphisms of the quartic surface $X$ is larger. It is the 
subgroup of index 2 of the group $\frac{1}{2}(\frakS_4\times \frakS_4):2$ isomorphic to the group of 
projective automorphisms of the desmic quartic surface $Y$ (see \cite[page 8]{DolgachevKondo}).
 
\end{remark}

\section{The Schur quartic surface}\label{schur}
The surface $X$ from the previous section is in fact projectively isomorphic to the Schur quartic surface. The change of coordinates 
$$(z_1,z_2,z_3,z_4) = (x+z,-y,w,x-z)$$
transforms the equation \eqref{eqndesmic} to the standard equation of the Schur quartic
$$-x(x^3-y^3)+z(z^3-w^3) = 0.$$
The extra automorphism of the surface is given by 
\begin{multline*}(z_1,z_2,z_3,z_4)\mapsto \bigl(\tfrac12 (\sqrt{-1}+1)z_1+\tfrac12 (\sqrt{-1}-1)z_4,\sqrt{-1}z_2,z_3,\\ \tfrac12 (\sqrt{-1}-1)z_1+\tfrac12 (\sqrt{-1}+1)z_4\bigr).\end{multline*}
It does not belong to $G$; it maps the reflection plane $V(z_1)$ to the plane $V(z_1-\sqrt{-1}z_4)$.
This agrees with the fact that the group of projective automorphisms 
of the Schur quartic is a group of order $2\cdot 576$ containing $W(D_4):3$ as a subgroup of index $2$ \cite{Hohn}. On the other hand,
the stabilizer of $X$ in $G$ is isomorphic to $W(D_4):3$, and its quotient by the central involution $\iota$ (see below) is isomorphic to the group of automorphisms of the special desmic surface, which is isomorphic 
to  $W(D_4)/(w_0):3$, where $w_0$ generates the center \cite{DolgachevKondo}. 

The transcendental lattice $T(Y)$ is the transcendental lattice of the K3-model of the Kummer surface 
$\textrm{Kum}(E_\rho\times E_\rho)$. It is known to be isomorphic to $A_2(2)$, 
where $A_2$ is a positive definite root lattice of type $A_2$. It can be given by the matrix
$\bigl(\begin{smallmatrix}4&2\\
2&4\end{smallmatrix}\bigr)$. This agrees with the fact that 
the transcendental lattice of the Schur quartic surface is isomorphic to $A_2(4)$. 
It is contained in the list of K3 surfaces with the Picard number $20$ and the discriminant $\le 100$
which are isomorphic to quartic surfaces \cite{Degtyarev}.

Recall that we have found 46 lines on $X$. The extra automorphism preserves the set of $16$ A-lines; it maps the six B-lines 
$L_{1i},L_{2i}$ to the six parasitic lines, and the $18$ B-lines $(1i)\cap(4j)$ to $18$ new lines.

We can describe all 64  lines including the new ones as follows.
 Let $\phi = x(x^3-y^3)$ and let $\Gamma_\phi$ be the group of order $48$ of 
 matrices $A\in \mathrm{GL}_2(\bbC)$ with $\phi(A(x,y)) = \phi(x,y)$. 
 The $64$ lines on $X$ are the $16$ lines joining the four points of $X\cap V(z,w)$ with the four 
 points of $X\cap V(x,y)$ (these are the A-lines) and the $48$ lines $\{(z,w) = A(x,y)\}$, 
 $A\in \Gamma_\phi$. The B-lines correspond to the matrices with $\det A\in \{1,\rho,\rho^2\}$, 
 the parasitic lines to the diagonal matrices with $\det A\in\{-1,-\rho,-\rho^2\}$, 
 and the remaining $18$ lines to the non-diagonal matrices with $\det A\in\{-1,-\rho,-\rho^2\}$; 
 for example, $\sqrt{3}z = x-y,\ \sqrt{3}w = -2x-y$. The $24$ lines that are neither A-lines 
 nor B-lines form $12$ pairs of skew lines, each fixed pointwise by an involution of type 
 2B (see Section \ref{sectinvol}).


The involution
$$\iota:(z_1,z_2,z_3,z_4)\mapsto (z_4,z_2,-z_3,z_1)$$
belongs to the Maschke group $G$. In the coordinates $(x,y,z,w)$, the involution is given by 
$$(x,y,z,w)\mapsto (-x,-y,z,w).$$
 It is of type 2A, and it leaves $X$ invariant.
It fixes pointwise the lines $V(z_3,z_1-z_4)$ and $V(z_2,z_1+z_4)$, which intersect $X$ at the eight points where four A-lines meet.
Hence, $\iota$ is a symplectic (Nikulin) involution of $X$. By \eqref{mb},
$f_\Co\circ \iota = (\alpha_0,\alpha_4,\alpha_2,\alpha_3,\alpha_1)$, i.e., $\iota$ induces the reflection of $\bbP_\Bu^4$ with respect to the
hyperplane $V(\alpha_1-\alpha_4)$ that cuts out $Y$. Thus, the restriction of $f_\Co$ to $X$ factors as
$$X\to X/(\iota)\dasharrow Y,$$
where the first map is of degree $2$ and the second one is of degree $3$. The involution $\iota$ is the only nontrivial projective
automorphism $g$ of $X$ with $f_\Co\circ g = f_\Co$ on $X$.

Let $X'$ be the minimal resolution of $X/(\iota)$, and let $\tilde{Y}$ be the K3-model of $Y$, the Kummer surface of $E_\rho\times E_\rho$;
its transcendental lattice is isomorphic to $A_2(2)$. The lattice $T(X')$ contains $\pi_*(T(X))\cong T(X)(2)\cong A_2(8)$ and the
pull-back of $T(\tilde{Y})$ under the map of degree $3$, which is isomorphic to $A_2(6)$. The only even binary lattice containing both is $A_2(2)$ (its discriminant is $12$ or $3$, and only $A_2(2)$ 
contains $A_2(8)$). Hence, $T(X')\cong T(\tilde{Y})$, and $X'$ is isomorphic to $\tilde{Y}$. One also checks that the images of the $64$ lines
together with the eight exceptional curves span a sublattice of $\Pic(X')$ of rank $20$ and discriminant $-12$.
So, the Burkhardt-Coble map defines a rational self-map of degree $3$ of the K3 surface $\tilde{Y}$. Its degree is not a square; this is possible
because $\tilde{Y}$ has complex multiplication by $\bbZ[\rho]$. The self-map 
acts on $T(\tilde{Y})$ as the multiplication by $1-\rho$,
up to a unit  (it acts on $T(\tilde{Y})\cong A_2(2)$ by an endomorphism of the Hodge 
structure, i.e., by multiplication by some $\alpha\in\bbZ[\rho]$, and $|\alpha|^2 = 3$ is its degree), as does the self-map of the Kummer surface induced by the 
endomorphism $(\mathrm{id},1-\rho)$ of $E_\rho\times E_\rho$.

\vskip6pt

\begin{remark} The $8$-regular line graph of order $24$ we realized on the 6-fold cover of the desmic surface is isomorphic 
to the graph from \cite{NaskreckiPokora}, which we mentioned in the Introduction. Its symmetry group 
is isomorphic to $\Delta:2$, where $\Delta$ is the central product of the preimages of the tetrahedral groups in 
the subgroup of 
$\mathrm{GL}(2)$ of matrices 
with determinant $\pm 1$. Its order is $2\cdot 24^2 = 2\cdot 576$ \cite{DIS}. The subgroup of symmetries realized by projective automorphisms of the surface preserving the set of B-lines is of order $576$, 
which is isomorphic to the group $W(D_4):3$ \cite{Hohn}. It is a subgroup of 
index 2 of $W(F_4)$. It coincides with the stabilizer of $X$ in $G$.
\end{remark}

\begin{remark} The Schur quartic surface is isomorphic to the Kummer surface of the product of two elliptic curves 
$E_{\rho}\times E$, where $E_{\rho}$ is an elliptic curve with complex multiplication by $\rho$ and $E$ is 
$2$-isogenous to $E_{\rho}$ \cite{Nukui}. Recall that our desmic quartic surface 
is birationally isomorphic to the Kummer surface
 $\textrm{Kum}(E_{\rho}\times E_{\rho})$. 
\end{remark}

The divisor classes of the proper transforms of $16$ lines and $12$ exceptional $(-2)$-curves on a K3-model of $Y$ 
generate a sublattice $\calL_Y$ of $\Pic(Y)$
of rank 19 \cite[Proposition 3.8]{DolgachevKondo}. However, the sublattice $\calL_X$ generated by A-lines and B-lines 
is of rank 16.

\section{The Hessian surface of the Clebsch diagonal cubic surface}\label{secthessian}
In the words of Bruce Hunt \cite[5.2.5]{Hunt}, we now come to a very beautiful case. There 
are hyperplanes in $\bbP_\Bu^4$ that 
intersect the Burkhardt quartic along the Hessian surface of the Clebsch diagonal cubic surface. These hyperplanes form an orbit of 
the Burkhardt group. The orbit contains the coordinate hyperplanes in coordinates $(x_1,\ldots,x_6)$. For example, we 
take $x_1 = 0$; it is the hyperplane $V(y_0+y_1+y_4)$ in the coordinates $(y_0,\ldots,y_4)$. 

Recall that the Hessian 
surface of any Sylvester nondegenerate nonsingular cubic surface $S$ contains 10 nodes and 10 lines 
isomorphic to the Desargues
configuration of lines and points in the plane of type $(10_3)$. 
This configuration coincides with the configuration of vertices and edges of the Sylvester pentahedron. 
If $S$ is the Clebsch diagonal surface, each node of 
the Hessian surface is an Eckardt point of $S$, and this causes the surface to contain 
  twenty more lines. They come in ten pairs; two lines in a pair intersect at a node,
 and also intersect the opposite line (considered as an edge of 
the Sylvester pentahedron).

Let $X$ be the preimage of the surface $Y = V(x_1)\cap \calB_4$ under the Burkhardt-Coble map.
 The equation of $X$ is 
\beq
-3\alpha_0+\alpha_1+\alpha_4=-3z_1z_2z_3z_4-z_1(z_2^3+z_3^3+z_4^3)+z_4(z_1^3+z_2^3-z_3^3) = 0.
\eeq
The surface is invariant with respect to the group $\frakS_5$ that acts on $Y$ by permuting $x_2,\ldots,x_6$. 
The corresponding transformations of $Y = V(y_0+y_1+y_4)\cap \calB_4$ in variables $y_0,y_1,y_2,y_3,y_4$ are
\[\begin{split}
&(23): (y_0,y_1,y_2,y_3,y_4)\mapsto (y_0,y_4,y_2,y_3,y_1),\\
&(34):(y_0,y_1,y_2,y_3,y_4)\mapsto (y_0-\rho^2y_1-y_2-y_3-\rho y_4,\\
&-2\rho y_0+2y_1-\rho y_2-\rho y_3-\rho^2 y_4, \\
&-2y_0-\rho^2 y_1+2y_2-y_3-\rho y_4,
-2y_0-\rho^2y_1-y_2+2y_3-\rho y_4, \\
&-2\rho^2y_0-\rho y_1-\rho^2y_2-\rho^2y_3+2y_4),\\
&(45): (y_0,y_1,y_2,y_3,y_4)\mapsto (y_0,y_1,\rho^2y_3,\rho y_2,y_4),\\
&(56): (y_0,y_1,y_2,y_3,y_4)\mapsto (y_0,y_1,y_3,y_2,y_4).
\end{split}
\]
This corresponds to the following transformations of variables $(z_1,z_2,z_3,z_4)$ in $\bbP_\Ma^3$:
\[
\begin{split}
&(23): (z_1,z_2,z_3,z_4)\mapsto (z_4,z_2,-z_3,z_1),\\
&(34): (z_1,z_2,z_3,z_4)\mapsto (z_2+z_3+\rho z_4,\, -\rho z_1-\rho^2z_3+z_4, \\
&\qquad\quad -\rho z_1+\rho^2z_2-z_4,\, -z_1-\rho z_2+\rho z_3),\\
&(45): (z_1,z_2,z_3,z_4)\mapsto (-z_1,\rho^2z_3,\rho z_2,z_4),\\
&(56): (z_1,z_2,z_3,z_4)\mapsto (-z_1,z_3,z_2,z_4).
\end{split}
\]
Recall that the group $\frakS_5$ admits two non-isomorphic linear representations of dimension $4$. They define the same 
irreducible $3$-dimensional projective representation realized by permutations of coordinates 
in  $V(\sum x_i)\subset \bbP^4$. The group $2.\frakS_5$ admits a non-isomorphic irreducible projective representation 
in $\bbP^3$ that comes from its irreducible linear representation of dimension $4$. We call it the 
\emph{non-standard projective representation} of $\frakS_5$. 
The value of the character 
on the conjugacy class of a lift of a transposition to $2.\frakS_5$ is equal to $0$. Looking at the formulas from above, we see 
that our representation is isomorphic to this one. The geometry of the restriction of $2.\frakS_5$  
to the alternating subgroup 
$\frakA_5$ was studied 
in \cite{Cheltsov} and \cite{DolgIcos}. It was shown in loc. cit. that an irreducible 
$\frakA_5$-invariant quartic belongs to a pencil spanned by the tangential ruled surfaces of two invariant 
twisted cubics in $\bbP^3$. In different coordinates, an explicit formula for the pencil is given 
in \cite[4.8]{DolgIcos}.

We expect to find ten A-lines, which are mapped to the edges of the Sylvester pentahedron, and 
twenty B-lines, which are mapped by dual pairs to its vertices.
We also expect that the twenty exceptional curves of the blow-up of 40 base points on $X$ 
 are mapped to twenty extra lines on the Hessian surface. The remaining 20 exceptional curves should 
 map isomorphically onto the edges of the pentahedron, two onto each edge.
The following computations confirm this expectation.  

By substituting 
$z_4 = \rho^iz_2+\rho^jz_3 , z_1= \rho^lz_2-\rho^kz_3$ in $-3\alpha_0+\alpha_1+\alpha_4$ we find the conditions 
on $(i,j,k,l)$ in order that the equation defines an A-line or B-line of the form $(1\ast)\cap (4\ast)$ contained in the surface $X$. 
The computations give the list
of twelve B-lines 
\begin{equation}\label{b-lines}
\def\no#1{{\scriptstyle#1}\colon}
\def\sp{\ \,}
\scalebox{0.9}{$\alignedat6
\no{(B1)} (14)\cap (47),\quad \no{(B2)} (15)\cap (48),\\
\no{(B3)} (14)\cap (49), \quad \no{(B4)} (16)\cap (48),\\
\no{(B5)} (15)\cap (49), \quad \no{(B6)} (16)\cap (47),\\
\no{(B7)} (17)\cap (46), \quad \no{(B8)} (19)\cap (45),\\
\no{(B9)} (17)\cap (44), \quad \no{(B10)} (18)\cap (45),\\
\no{(B11)} (18)\cap (46), \quad \no{(B12)} (19)\cap (44),\\
 \endalignedat$}
\end{equation}
and six A-lines
\begin{equation*}
\def\no#1{{\scriptstyle#1}\colon}
\def\sp{\ \,}
\scalebox{0.9}{$\alignedat6
\no{(A1)} (14)\cap (48),\quad \no{(A2)} (15)\cap (47), \quad \no{(A3)} (16)\cap (49),\\
\no{(A4)} (17)\cap (45), \quad \no{(A5)} (18)\cap (44), \quad \no{(A6)} (19)\cap (46).
 \endalignedat$}
\end{equation*}

By substituting $z_3 = -\rho^iz_1+\rho^jz_4 , z_2= \rho^kz_1+\rho^nz_4$, we find 15 lines. Twelve of them are B-lines from the previous 
list, and three new A-lines 
\begin{equation*}
\def\no#1{{\scriptstyle#1}\colon}
\def\sp{\ \,}
\scalebox{0.9}{$\alignedat6
\no{(A7)} (21)\cap (31),\quad \no{(A8)} (25)\cap (37), \quad \no{(A9)} (28)\cap (34),\\
 \endalignedat$}
\end{equation*}
The tenth A-line is 
\begin{equation*}
\def\no#1{{\scriptstyle#1}\colon}
\def\sp{\ \,}
\scalebox{0.9}{$\alignedat6
\no{(A10)} V(z_1,z_4). \qquad \qquad \qquad \qquad
 \endalignedat$}
\end{equation*}
We also have eight B-lines contained in one of the coordinate planes
\begin{equation}\label{newb-lines}
\def\no#1{{\scriptstyle#1}\colon}
\def\sp{\ \,}
\scalebox{0.9}{$\alignedat6
\no{(B13)} V(z_1,z_2-z_3), \quad \no{(B14)} V(z_1,z_2-\rho z_3), \quad \no{(B15)} V(z_1,z_2-\rho^2z_3),\\
\no{(B16)} V(z_4,z_2+z_3), \quad \no{(B17)} V(z_4,z_2+\rho z_3), \quad \no{(B18)} V(z_4,z_2+\rho^2z_3),\\
 \no{(B19)} V(z_3,z_1-z_4), \quad \no{(B20)} V(z_2,z_1+z_4). \qquad \qquad\qquad
 \endalignedat$}
\end{equation}
This gives us the list of 20  B-lines and 10 A-lines contained in $X$.
 
 \vskip6pt
In fact, as in the case of the 6-fold cover of a special desmic surface, the surface $X$ contains more 
lines; $30$ of them.  An example is the line 
\beq\label{newline}
V(z_4-\lambda z_1,\ z_3+z_1-\lambda^{-1}z_2),
\eeq
 where $\lambda = \frac{1+\sqrt{5}}{2}$ is the golden ratio.

The Burkhardt-Coble map sends each of them 
birationally onto a rational plane quartic curve on $Y$. This curve is the section of $Y$ by a plane passing 
through two nodes of $Y$ that do not lie on a common edge of the Sylvester pentahedron, and tangent to $Y$ at 
one more point. For example, in the x-coordinates, the image of the line \eqref{newline} is the intersection of the Hessian surface 
$V(x_1)\cap \calB_4$ with the hyperplane $8x_4+(1-\sqrt{-15})(x_2+x_5) = 0$.

There are $15$ such pairs of nodes, and each pair is the image of two skew lines. Each of the 
$30$ lines meets $4$ A-lines, $4$ B-lines (two dual pairs, which are mapped to the two nodes), and $8$ of the 
remaining lines. The remaining lines form an $8$-regular graph of order $30$ with characteristic polynomial 
$(t-8)(t-2)^{15}(t+2)^9(t+4)^5$.  They lie by threes in $40$ planes, each of which also contains one A-line. 
Each edge of the graph lies in exactly one such triple; the graph is a double cover of the triangular graph $T(6)$ (cf. the remark below), and its automorphism group is of order $1440$.

Here, in \eqref{b-lines} and in the last row in \eqref{newb-lines}, each row contains a pair of dual lines that are mapped to the same node 
of the Hessian surface. Also, the three columns in \eqref{newb-lines} are pairs of dual B-lines. Computing the 
intersection matrix of 30 lines, we find the following:

\begin{enumerate}
\item The set of twenty B-lines  defines a $6$-regular graph of order 20 with the characteristic polynomial 
$(t-6)(t+3)^4(t-1)^4(t+2)^5(t-2)^6$. Its group of symmetries is isomorphic to $\frakS_5\times 2$. It acts transitively on the vertices.
The subgroup $\frakS_5$ is realized by automorphisms of the surface. The additional involution is defined by switching the two lines in each pair of dual B-lines 
and acting identically on A-lines.
\item The set of A-lines consists of ten skew lines.
\item The set of A-lines   
and the set of B-lines form 
a configuration $(10_8,20_4)$. 
\item The intersection matrix of the ten A-lines and twenty B-lines is of rank $15$.
\end{enumerate}

\begin{remark} The quotient of the graph of B-lines by the duality involution is a strongly regular graph with parameters 
$(10,6,3,4)$. Its characteristic polynomial is equal to $(t-6)(t-1)^4(t+2)^5$. In the notation of graph theory, it is the graph $T(5)$. It is isomorphic to the graph whose vertices are subsets 
of $\{1,2,3,4,5\}$ of cardinality 2, where two vertices are adjacent  if the subsets have a common element.  The $\frakS_5$ symmetry 
becomes obvious. The picture of the graph can be found in \cite[page 156, X20]{Atlas}. Similarly, one defines the $(2n-4)$-regular graph $T(n)$ of order $\binom{n}{2}$. The graph contains two disjoint pentagons formed by the subsets 
$\{(12), (23), (34), (45), (15)\},$ and $\{(13),(35), (25), (24), (14)\}$.  The isomorphism of our graph with this graph is defined by 
the bijection
$$\begin{smallmatrix}(12)&(23)&(34)&(45)&(15)&(13)&(35)&(25)&(24)&(14)\\
(B7,B8)&(B19,B20)&(B1,B2)&(B15,B18)&(B13,B16)&(B5,B6)&(B3,B4)&(B11,B12)&(B9,B10)&(B14,B17)\end{smallmatrix}
$$
The graph of B-lines is a connected double cover of this graph. It is isomorphic to 
the \emph{dodecahedron $2$-distance graph}. Its vertices are the vertices of a dodecahedron, and two vertices are adjacent 
if they are at distance equal to $2$. In other words, a vertex is adjacent to two vertices in each pentagon that contains it 
but not lying on a common edge with it. 
\end{remark}

Let 
$$\mathcal{F} = \{(z,H)\in \bbP_\Ma^3\times \check{\bbP}_\Bu^4: z\in f_\Co^{-1}(H)\}$$
be the universal family of the linear system $L$ of quartics defining the Burkhardt-Coble map $f_\Co$.
The second projection defines a fibration 
$$\pi:\mathcal{F}\to \check{\bbP}_\Bu^4$$
whose fibers are quartic surfaces. There are special subvarieties of $\check{\bbP}_\Bu^4$ worth mentioning.
\begin{enumerate}
\item The discriminant locus $\Delta$ of the fibration is the dual hypersurface of the 
Burkhardt quartic.
Its degree is equal to $18$. 
According to Coble, the fiber over a general point $H(y) = \mathbb{T}_y(\calB_4)$ of $\Delta$ is a 
Weddle quartic surface with 6 nodes equal to the fiber $f_\Co^{-1}(y)$ \cite{Coble}. 
Recall that a Weddle surface is a birational model of a Kummer surface 
of the Jacobian of a genus 2 curve. 
\item We have the union of $45$ hyperplanes in the base dual to the 45 nodes of $\calB_4$. 
The preimage of one of these hyperplanes is the hypersurface of quartic surfaces from  $L$ 
that contains one self-dual pair of B-lines. 
\item The 40 Steiner hyperplanes define 40 special points in the base; the 
fibers over these points are tetrahedra of planes. 
\item The 45 reflection hyperplanes define a set of $45$ points in the base, the fibers of which 
are isomorphic to Schur quartic surfaces with $64$ lines.
\item The $216 = [W(E_6)':\frakS_5]$ hyperplanes that cut out on $\calB_4$ the Hessian surface of the Clebsch diagonal cubic surface 
define $216$ points; the fibers over these points are $6$-fold covers of this Hessian surface with $60$ lines.
\end{enumerate} 

Our final observation is that the Picard number of the nonsingular K3-model of the Hessian 
surface is equal to 20, and the transcendental lattice is given by the matrix
$\bigl(\begin{smallmatrix}4&1\\
1&4\end{smallmatrix}\bigr)$ \cite[page 277]{Kondo}. So, the Picard number of the
smooth quartic surface $X$ is also equal to 20. In fact, $X$ contains $60$ lines, and their classes span a sublattice of $\Pic(X)$
of rank $20$ and discriminant $-60$; hence, the discriminant of $T(X)$ is equal to $60$ or $15$. 

In fact, the discriminant is equal to $60$, and the lines span the whole Picard lattice. Indeed, the 
discriminant group of the lattice spanned by the $60$ lines is $\bbZ/2\oplus\bbZ/30$, so a proper even 
overlattice has index $2$, and there are exactly two of them. Each of them contains $(-2)$-vectors orthogonal 
to $h$, which is impossible since $h$ is ample, and $60$ new vectors $e$ with $e^2=-2$ and $e\cdot h = 1$, 
which would be classes of further lines. Comparing the discriminant forms, we find that 
$T(X)\cong\bigl(\begin{smallmatrix}4&2\\2&16\end{smallmatrix}\bigr)$; this is $[4,2,16]$ in the notation 
of \cite{Degtyarev}, and it is isometric to a sublattice of index $2$ of the transcendental lattice 
$\bigl(\begin{smallmatrix}4&1\\1&4\end{smallmatrix}\bigr)$ of the K3-model of the Hessian surface. Note that the K3-model of the Hessian surface has maximal finite symplectic group of automorphisms 
isomorphic to $\frakS_5$; however, the group does not act symplectically on our 6-fold cover $X$ of the surface.

\section{Burkhardt quartic surfaces}\label{sectburkhardt}
A \emph{Burkhardt quartic surface} is a nonsingular hyperplane section $X_H = \calB_4\cap H$ of the Burkhardt quartic.
It contains the $40$ lines $H\cap\Pi'$, where $\Pi'$ runs over the $j$-planes, and two of them meet if and only if
the corresponding $j$-planes meet along a $\kappa$-line. This gives a $12$-regular line graph of order $40$.

Recall the  modular interpretation of $\calB_4$, which is similar to the modular interpretation of the 
Segre cubic primal $\calS_3$. The dual hypersurface $\calS_3^*$ of $\calS_3$ is the 
Castelnuovo-Richmond-Igusa quartic hypersurface in $\bbP^4$ 
which carries the Cremona-Richmond configuration $(15_3)$ of double lines and their intersection points.
It is isomorphic to the Satake compactification $X(\Gamma_2(2))$ of the moduli space 
$\calA_2(2)$ of principally polarized abelian surfaces with level $2$ structure. 
The double lines of $\calS_3^*$ and their intersection points form the boundary of the compactification. The points are the zero-dimensional components, the cusps.

By the modular interpretation of the Satake compactification,  the boundary components correspond to isotropic lines and points, respectively,
in the symplectic linear space $\bbF_2^4$. The group $\PSp_4(\bbF_2)$ is isomorphic to $\frakS_6$ and acts by permutation of coordinates 
on the Segre cubic and its dual quartic hypersurface.

The dual $\calB_4^*$ of the Burkhardt quartic $\calB_4$ is a hypersurface of degree 18. Its 
normalization is isomorphic to the Satake compactification $X(\Gamma_2(3))$ of 
the moduli space 
$\calA_2(3)$ of principally polarized abelian surfaces with level $3$ structure \cite{Freitag}. Its boundary consists of 40 lines, each 
containing four cusps forming a symmetric configuration 
$(40_4)$. It is isomorphic to the configuration $W(3)$ of isotropic planes and isotropic lines in the symplectic space
$\bbF_3^4$. The rational duality map $d:\calB_4\da \calB_4^*$ 
is resolved by the blow-up $\pi:X\to \calB_4$ of the 45 singular points of $\calB_4$, followed by the blow-down 
$\sigma:X\to X(\Gamma_2(3))$ of the proper transforms of the Jacobi planes to the boundary. The $\kappa$-lines are mapped 
to the cusps. We have the following commutative diagram of rational maps
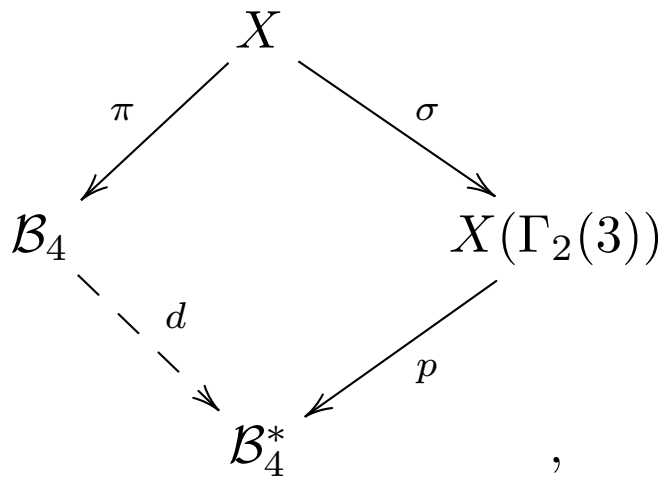
\[
\xymatrix{&X\ar[dl]_\pi\ar[dr]^\sigma&\\
\calB_4\ar@{-->}[dr]^{d}&&X(\Gamma_2(3))\ar[dl]^{p}\\
&\calB_4^*&,}
 \]
where $p$ is the normalization map. 

The images of the exceptional divisors of the blow-up map $\pi$ in $X(\Gamma_2(3))$ are Humbert surfaces, 
 which parametrize abelian surfaces with reducible polarizations, 
i.e., the products of two elliptic curves $E_1\times E_2$ with level 3 structure \cite[Thm.~5.7.2, \S 5.7.3]{Hunt}.
 The level 3 structure on the product determines a decomposition $E_1[3]\oplus E_2[3]$ of the group of 
 $3$-torsion points. It corresponds to the decomposition of $\bbF_3^4$ into the orthogonal sum of two hyperbolic 
 spaces $L\oplus L^\perp$.
 
 This is similar to the case 
of the Segre cubic $\calS_3$, where the images of the exceptional divisors under the map to $\calS_3^*$ are cut out by 
hyperplanes tangent to  $\calS_3^*$ along a quadric surface. They also parametrize the products of elliptic curves 
with level 2 structure.

\vskip5pt
For any finite field $\bbF_q$, the configuration $W(q)$ formed by isotropic lines and planes in $\bbF_q^4$ 
is an example of a \emph{generalized quadrangle}. 
Recall that a generalized quadrangle $GQ(s,t)$ is an incidence structure of points and lines, with $s+1$ points on each line and $t+1$ lines through each point,
such that two points lie on at most one line and, for a point $x$ not on a line $L$, there is a unique line through $x$ meeting $L$.
The \emph{collinearity graph} of $GQ(s,t)$ is the graph whose vertices are points in $GQ(s,t)$ and 
two points are adjacent if they lie in the same line 
in $GQ(s,t)$. The collinearity graph is a strongly regular graph with parameters $((s+1)(st+1),s(t+1),s-1,t+1)$, 
see \cite[1.2]{PayneThas}. 

For non-collinear points $x,y$,
the set $\{x,y\}^\perp$ of points collinear with both has $t+1$ elements and 
$|\{x,y\}^{\perp\perp}|\le t+1$; we say that the point $x$ is \emph{regular} if 
equality holds for all $y$ not collinear with $x$. The quadrangle $W(q)$ can be characterized among all $GQ(s,s)$ with 
$s > 1$ by the property 
that all its points are regular \cite[5.2.1]{PayneThas}. 

The collinearity graph of $W(3)$ is a strongly regular graph with parameters $(40,12,2,4)$. We have shown that 
the line graph on a Burkhardt quartic surface $X_H$ is isomorphic to the incidence graph of Jacobi planes and 
$\kappa$-lines, and the latter is isomorphic to the collinearity graph of $W(3)$. In the sequel, we will give another proof of 
this result which does not use the modular interpretation of the Burkhardt quartic $\calB_4$.
We will also show that the strongly regular graph $\Gamma$ with the same parameters $(40,12,2,4)$ formed by the 
A-lines and B-lines on the 6-fold cover $X$ of 
the special desmic quartic surface 
is not isomorphic to the collinearity graph of $W(3)$. Note that there are exactly 28 isomorphism classes of strongly regular graphs 
with parameters $(40,12,2,4)$ \cite{Spence}.

Let $\calS$ be the incidence structure of the $40$ reflection planes in $\bbP^3_\Ma$ and the $40$ tetrahedra listed in Section \ref{sectBC}.
We write $\Pi\sim\Pi'$ if two distinct planes lie in a common tetrahedron.

\begin{lemma}\label{lempoles} For distinct reflection planes, $x_\Pi\in\Pi'$ if and only if $\Pi\sim\Pi'$. Moreover, in each tetrahedron the pole of a face is the opposite vertex \cite[\S 5.3.1]{Hunt}.
\end{lemma}

\begin{proof} This holds for the tetrahedron $V(z_1z_2z_3z_4)$, whose face $z_k=0$ has pole $e_k$. Since $G$ is transitive on the tetrahedra \cite[\S 5.2.1]{Hunt} and $\Pi\mapsto x_\Pi$ is $G$-equivariant,
$x_\Pi$ lies on the three other faces of each of the four tetrahedra containing $\Pi$, i.e., on the $12$ planes $\Pi'\sim\Pi$, and on no other reflection plane by Section \ref{sectwitting}.
\end{proof}

\begin{proposition}\label{propW3} The incidence structure $\calS$ is isomorphic to $W(3)$.
Fix such an isomorphism, and denote by $\Pi_p$ the reflection plane corresponding to a point
$p\in\bbP^3(\bbF_3)$. Then:
\begin{enumerate}
\item The A-lines are the lines $\Pi_p\cap\Pi_q$, where $p\ne q$ are collinear points of $W(3)$.
Thus the A-lines correspond to the edges of the collinearity graph of $W(3)$.
\item The B-lines are the lines $\ell_L = \bigcap_{p\in\bbP(L)}\Pi_p$, where $L\subset\bbF_3^4$
is a $2$-dimensional subspace on which the symplectic form $\omega$ is nondegenerate. Equivalently,
$\bbP(L) = \{p,q\}^{\perp\perp}$ for two non-collinear points $p,q$, and $\ell_L$ lies in exactly
the four reflection planes $\Pi_p$, $p\in\bbP(L)$.
\item Two B-lines $\ell_L$ and $\ell_{L'}$ are dual with respect to the Hermitian form if and
only if $L' = L^\perp$.
\end{enumerate}
\end{proposition}

\begin{proof} Two planes of a tetrahedron meet along an A-line, which lies in exactly two reflection planes. Since there are $40\binom42 = 240$ A-lines, two planes lie in at most one tetrahedron.
If $\Pi\notin T$ were collinear with two planes of $T$, then by Lemma \ref{lempoles} $x_\Pi$ would lie on their common edge, whose only base points are the two other vertices of $T$.
Since $4\cdot 9 = 40-4$, every $\Pi\notin T$ is collinear with exactly one plane of $T$, so $\calS$ is a $GQ(3,3)$.
If $\Pi_1\not\sim\Pi_2$, then $\ell = \Pi_1\cap\Pi_2$ is a B-line lying in exactly four reflection planes $\Pi_1,\ldots,\Pi_4$, and by Lemma \ref{lempoles},
$\Pi\in\{\Pi_i,\Pi_j\}^\perp$ if and only if $x_\Pi\in\ell$, for any $i\ne j$. Hence $\{\Pi_1,\Pi_2\}^{\perp\perp} = \{\Pi_1,\ldots,\Pi_4\}$, all points are regular, and $\calS\cong W(3)$.
This proves (1) and (2). Finally, if $\ell = \ell_L$, then $\{\Pi_1,\Pi_2\}^\perp$ consists of
the planes $\Pi_p$, $p\in\bbP(L^\perp)$. The line dual to $\ell_L$ contains the poles
$x_{\Pi_1},\ldots,x_{\Pi_4}$, and by Lemma \ref{lempoles} these are also the base points on
$\ell_{L^\perp}$. Hence the B-line dual to $\ell_L$ is $\ell_{L^\perp}$, which proves (3).
\end{proof}

The map $f_\Co$ sends reflection planes to $j$-planes, tetrahedra to Steiner hyperplanes, A-lines onto $\kappa$-lines, and dual pairs of B-lines to nodes, and each $j$-plane meets exactly $12$ others along $\kappa$-lines \cite[\S 5.2.1]{Hunt}. Hence:

\begin{corollary}\label{corBurkhardt} The $j$-planes and Steiner hyperplanes form the quadrangle $W(3)$, the $45$ nodes of $\calB_4$ correspond to the orthogonal decompositions
$\bbF_3^4 = L\oplus L^\perp$ into hyperbolic planes, and the line graph of a Burkhardt quartic surface is the collinearity graph of $W(3)$.
It is strongly regular with parameters $(40,12,2,4)$ and characteristic polynomial $(t-12)(t+4)^{15}(t-2)^{24}$.
\end{corollary}

This agrees with the modular interpretation. 
\medskip

\begin{theorem}\label{thmnoniso} The line graph $\Gamma$ of the $40$ A-lines and B-lines on the six-fold cover $X$ of the special desmic surface (Section \ref{sectdesmic}) is not isomorphic to the line graph of a Burkhardt quartic surface.
\end{theorem}

\begin{proof} We know that $\Gamma$ contains the rook graph $K = K_4\square K_4$ formed by the $16$ A-lines (Remark \ref{fermat}), 
and the line graph of a Burkhardt quartic surface is the collinearity graph of $W(3)$ (Corollary \ref{corBurkhardt}). Let us show that such a graph 
is not contained in the collinearity graph of $W(3)$. First, we show that the 16 points from $K$ in the symplectic 
$\bbP^3(\bbF_3)$ are points on a nondegenerate hyperbolic quadric $Q$ 
(i.e., a quadric containing 16 points versus an elliptic quadric that contains 10 points). In fact, the set of vertices 
in $K$ is the union of four skew lines $L_1,\ldots, L_4$. Three skew lines $L_1, L_2, L_3$ determine uniquely a non-degenerate quadric 
with 12 points. So, the quadric must be hyperbolic. It contains 8 lines, four on each ruling. The remaining 4 points must 
be on the fourth line $L$ skew to 
$L_1,L_2,L_3$. The other ruling contains four lines $M_1, M_2, M_3, M_4$, each intersecting $L_1,L_2,L_3,L$. Since the columns of $K$ are isotropic lines meeting $L_1,L_2,L_3$, 
they are the lines $M_j$, and we see that $L = L_4$. Now, we take $x\in Q$; it lies 
on 4 isotropic lines in $\bbP^3(\bbF_3)$. Two of them are not contained in $Q$. 
If one of them intersects $Q$ at a second point $x'$, then $x$ and $x'$ are collinear points of $K$ 
not lying on a common row or column of $K$, which is impossible (otherwise, together with a point of $K$ adjacent to both, they would form a triangle not contained in an isotropic line). So, the two 
isotropic lines must be contained 
in the tangent plane $\mathbb{T}_x(Q)$ of $Q$ at the point $x$, and the orthogonal complement $x^\perp$ of $x$ with respect to the 
symplectic form coincides with $\mathbb{T}_x(Q)(\bbF_3)$. Now, take a point $y\not\in Q$. 
A point $x\in Q$ is collinear with $y$ if and only if 
$y\in x^\perp = \mathbb{T}_x(Q)(\bbF_3)$. In other words, $x$ belongs to the polar plane $P_y(Q)$ of $y$ with 
respect to $Q$ \cite[Vol. 1, \S 1.1]{CAG}. The intersection 
$y^\perp\cap Q$ $= P_y(Q)\cap Q$ is a conic that contains 4 points over $\bbF_3$. 
Since these four points span both planes, $y^\perp = P_y(Q)$. However, each point is isotropic, so $y$ also belongs 
to the polar plane. Since the characteristic of $\bbF_3$ is not $2$, a point $y$ outside the quadric does not 
lie in its polar plane $P_y(Q)$. This contradiction proves the theorem.
\end{proof}

\begin{remark}\label{remdual} In fact, 
$\Gamma$ is the collinearity graph of the generalized quadrangle 
$Q(4,3)$ formed by points and lines in a quadric $\tilde{Q}$ in $\bbP^{4}(\bbF_3)$: 
the $4$-cliques of $\Gamma$ form a generalized quadrangle of order $(3,3)$, which is isomorphic to $W(3)$ or 
$Q(4,3)$ \cite[6.2.1]{PayneThas}, and the theorem excludes $W(3)$. This generalized quadrangle is the dual 
of the generalized quadrangle $W(3)$, and it is known that it is not isomorphic to $W(3)$ \cite[3.2.1, 6.2.1]{PayneThas}. 
 The computation of the incidence relation $(16_6,24_4)$ between A-lines and B-lines 
shows that each B-line intersects four A-lines, corresponding to four points on $Q$ that 
belong to an irreducible conic in $Q$. Here the A-lines correspond to the 16 points of a hyperbolic 
section $Q$ of $\tilde{Q}$. As we saw in the proof, this 
is exactly what happens in $Q(4,3)$. Also, each A-line intersects exactly six B-lines; namely, they form 
three dual pairs, and the two B-lines of a dual pair meet the same four A-lines.
This is exactly what happens in $Q(4,3)$.
\end{remark}

\begin{remark} The Burkhardt quartic is rational. There are two original proofs of this fact by Baker 
\cite[\S 14]{Baker} and Todd \cite{Todd2} (see \cite[\S 5.2.7]{Hunt}).
Baker's rational parametrization is achieved by the linear system of quartic surfaces containing 
nine lines on the Fermat cubic surface cut out by another cubic surface. The nine lines form
 three tritangent planes with double points at the three 
in these planes. The triad of tritangent planes is contained in a pair of conjugate triads of tritangent planes
(\cite[Vol. 1, 9.1]{CAG}). 

Todd's rational parametrization is defined by  
 quartic surfaces in $\bbP^3$ that contain the sides of a skew pentagon $ABCDE$
and five lines $A\alpha,\ldots,E\epsilon$ ($\alpha\in CD,\ldots,\epsilon\in BC$) forming a closed pentagon. 
The quartic surfaces have ordinary double points at $A,\ldots,E$. 

Note that a pair of conjugate triads of tritangent planes on a general cubic surface defines a configuration 
of 9 lines, each contained in two tritangent planes and, therefore, intersecting four other lines. This defines a 
strongly regular line graph on the cubic surface with parameters $(9,4,1,2)$. It is isomorphic to the \emph{Paley graph} of order 9. 
Counting parameters, we find a 7-dimensional linear system of quartic surfaces containing the nine lines. A general member of 
the linear system is a smooth quartic surface containing the Paley line graph.  

\end{remark}

\begin{remark}The $40$ lines on $X_H$ span a $3$-elementary lattice of rank $16$ with discriminant group $(\bbZ/3)^5$; the $20$ lines on the residual quartic surfaces $Q_H$ of Section 2 span a lattice of rank $12$
with discriminant group $(\bbZ/5)^2\oplus\bbZ/15$. Since these surfaces depend on $4$ and $8$ parameters, 
respectively, we expect these lattices to have finite index in the Picard lattices.
\end{remark}

\section{Involutions in the Maschke and the Burkhardt groups}\label{sectinvol}
 It is known that the simple group $W(E_6)'$ contains two conjugacy classes of involutions, 
denoted by 2A and 2B in the ATLAS. The centralizer of an involution of class 2A is of order $576$,  and 
it is isomorphic to the group $W(D_4):3$. The centralizer of an involution of class 2B is of order $96$, and it is isomorphic to 
the group $W(D_4)/(w_0) \cong 2^2:\frakS_4$.

In the Maschke linear representation $V_4$, the traces of the conjugacy classes are equal 
to $0$. In the Burkhardt linear representation $V_5$, the trace of the conjugacy 
class 2A is equal to $-3$, 
and the trace of 2B is equal to $1$.

In the Maschke group, 
the conjugacy class 2A is represented by the projective involution 
$$g_1:(z_1,z_2,z_3,z_4)\mapsto (-z_1,z_2,z_4,z_3)$$
and the conjugacy class 2B is represented by the projective involution 
$$g_2:(z_1,z_2,z_3,z_4)\mapsto (-z_2,z_1,-z_4,z_3),$$
(see \cite[p. 322]{Maschke}).
The first involution fixes pointwise two dual skew B-lines 
$V(z_1,z_3-z_4)$ and $V(z_2,z_3+z_4)$. It confirms our earlier observation that we have $45$ pairs of dual B-lines. 
The second involution fixes pointwise two skew lines 
$ V(z_1\pm \sqrt{-1}z_2,z_3\pm\sqrt{-1}z_4)$. These lines are neither A-lines nor B-lines; they 
lie on two of the $45$ six-fold covers of desmic surfaces (not on the surface \eqref{eqndesmic}).
 The surface $X$ has three pairs of parasitic lines, each fixed pointwise by an involution of type 2B. 
 The remaining 18 lines from Section \ref{schur} form nine more such pairs. Altogether, there are $|W(E_6)'|/96 = 270$ involutions
 of type 2B; the pair of lines fixed by each of them lies on exactly two of the $45$ six-fold covers of desmic surfaces, and
 each cover contains $12$ such pairs.
 
 Let us look at the involutions in the Burkhardt group. 
 
Substituting the involutions $g_1$ and $g_2$ in the polynomials from \eqref{mb} that define the Burkhardt-Coble map, we find 
the actions $G_1$ and $G_2$ of $g_1$ and $g_2$ on the coordinates $(y_0,\ldots,y_4)$ in the Burkhardt space
\begin{eqnarray*}
G_1&:&(y_0,y_1,y_2,y_3,y_4)\mapsto (-y_0,-y_1,-y_2,-y_4,-y_3),\\
G_2&:&(y_0,y_1,y_2,y_3,y_4)\mapsto (y_0,y_2,y_1,y_4,y_3).
\end{eqnarray*}

 The involution $G_1$ is the reflection involution acting identically on the reflection hyperplane 
 $V(y_3-y_4)$. Both involutions leave the Steiner hyperplane $V(y_0)$ 
invariant. They generate a subgroup $2^2$ in its stabilizer subgroup. 
They act in the corresponding set of four Jacobi planes as the group generated by the transpositions $(12)$ and $(34)$.
The involution $g_2$ acts as the permutation $(12)(34)$ of the coordinate planes, and $G_2$ acts freely on the set of $j$-planes.
There is a splitting
$$(40,12) = (20,7)+(20,7)$$
of the configuration of $j$-planes and $\kappa$-lines -- see \cite{SzembergSzpond}. 
More precisely, there are Steiner hyperplanes $H_1,\ldots,H_5$, $H_1',\ldots,H_5'$ such that 
$\prod H_i-c\prod H_j' = K\cdot \calB_4$ for some hyperplane $K$ and $c\ne 0$, so $\calB_4$ is a residual quartic 
hypersurface of the Pascal construction from Section 2. For example, one can take the Steiner hyperplanes 
corresponding to the four-tuples No. 1, 4, 7, 11, 40 and No. 38, 22, 18, 14, 13 from Section 4. Altogether, there are 
exactly $216$ sets of $20$ $j$-planes obtained in this way. The $20$ $j$-planes $H_i\cap H_j'$, $i\ne j$, form the 
configuration $(20,7)$ from Section 2: each of them meets three $j$-planes in $H_i$, three $j$-planes in $H_j'$, and 
the $j$-plane $H_j\cap H_i'$ along a line. Each of the remaining $20$ $j$-planes also meets exactly $7$ of the 
remaining $j$-planes (and $5$ of the first twenty). However, the two halves are not isomorphic: no Steiner 
hyperplane contains four of the remaining $j$-planes, and the characteristic polynomial of the second graph is 
$(t-7)(t-2)^4(t-1)^6(t+1)^5(t+4)^4$. The splitting is not induced by $G_2$: there are splittings into two 
$7$-regular halves interchanged by $G_2$, but these halves are not isomorphic to the graph from Section 2. 
In particular, a Burkhardt quartic surface is a special member of the $8$-dimensional family of quartic 
surfaces $Q_H$ from Section 2.
Hence, there is a similar splitting of 
the configuration of lines and intersection points on a nonsingular  Burkhardt quartic surface.

\end{document}